\documentclass[11pt]{article}
\usepackage[margin=1in]{geometry}
\usepackage{amsmath,amssymb,amsthm,mathtools,bm}
\usepackage{xcolor}
\definecolor{EvenRed}{HTML}{8D263A}
\definecolor{OddBlue}{HTML}{3D647D}
\definecolor{PlotGray}{HTML}{7A858C}
\usepackage{algorithm}
\usepackage{algpseudocode}
\usepackage{placeins}
\usepackage{enumitem}
\usepackage{tikz}
\usetikzlibrary{arrows.meta,positioning,calc,fit}
\usepackage{tikz-cd}
\usepackage[linktocpage,colorlinks,linkcolor=blue,anchorcolor=blue,citecolor=blue,urlcolor=blue]{hyperref}
\usepackage[authoryear,round]{natbib}
\usepackage[title,titletoc]{appendix}

\usepackage{aliascnt}

\theoremstyle{plain}

\newaliascnt{lemma}{theorem}
\newtheorem{lemma}[lemma]{Lemma}
\aliascntresetthe{lemma}

\newaliascnt{proposition}{theorem}
\newtheorem{proposition}[proposition]{Proposition}
\aliascntresetthe{proposition}

\newaliascnt{corollary}{theorem}

\aliascntresetthe{corollary}

\theoremstyle{definition}

\newaliascnt{assumption}{theorem}
\newtheorem{assumption}[assumption]{Assumption}
\aliascntresetthe{assumption}

\newaliascnt{definition}{theorem}
\newtheorem{definition}[definition]{Definition}
\aliascntresetthe{definition}

\newaliascnt{remark}{theorem}
\newtheorem{remark}[remark]{Remark}
\aliascntresetthe{remark}

\newaliascnt{example}{theorem}
\newtheorem{example}[example]{Example}
\aliascntresetthe{example}

\usepackage[nameinlink,noabbrev]{cleveref}

\crefname{theorem}{theorem}{theorems}
\Crefname{theorem}{Theorem}{Theorems}

\crefname{lemma}{lemma}{lemmas}
\Crefname{lemma}{Lemma}{Lemmas}

\crefname{proposition}{proposition}{propositions}
\Crefname{proposition}{Proposition}{Propositions}

\crefname{corollary}{corollary}{corollaries}
\Crefname{corollary}{Corollary}{Corollaries}

\crefname{assumption}{assumption}{assumptions}
\Crefname{assumption}{Assumption}{Assumptions}

\crefname{definition}{definition}{definitions}
\Crefname{definition}{Definition}{Definitions}

\crefname{remark}{remark}{remarks}
\Crefname{remark}{Remark}{Remarks}

\crefname{example}{example}{examples}
\Crefname{example}{Example}{Examples}

\crefname{appendix}{appendix}{appendices}
\Crefname{appendix}{Appendix}{Appendices}
\usepackage{pgfplots}
\pgfplotsset{compat=1.18}
\allowdisplaybreaks[1]
\AtBeginDocument{%
  \setlength{\abovedisplayskip}{7pt plus 2pt minus 3pt}%
  \setlength{\belowdisplayskip}{7pt plus 2pt minus 3pt}%
  \setlength{\abovedisplayshortskip}{0pt plus 2pt}%
  \setlength{\belowdisplayshortskip}{5pt plus 2pt minus 2pt}%
}

\usepackage{graphicx}
\graphicspath{{figs/}}
\usepackage{booktabs,array}
\usepackage[font=small,labelfont=bf]{caption}
\newcommand{\notes}[1]{\par\vspace{3pt}{\footnotesize\leftskip=0pt\rightskip=0pt\parfillskip=0pt plus 1fil\noindent\textit{Notes.} #1\par}}

\hypersetup{pdftitle={A Small Residual Is Not a Small Error: Online Automatic Preconditioning for Label-Free Training of Neural Operators},pdfauthor={Chang He, Shuzhong Zhang and Shancong Mou},pdfsubject={Neural operators, physics-informed learning, automatic preconditioning}}

\newcommand{\bE}{\mathbb{E}}
\newcommand{\bR}{\mathbb{R}}
\newcommand{\norm}[1]{\lVert #1\rVert}

\newcommand{\cO}{\mathcal{O}}

\newcommand{\cF}{\mathcal{F}}

\newcommand{\eps}{\varepsilon}
\DeclareMathOperator*{\argmin}{argmin}

\newcommand{\cB}{\mathcal{B}}
\newcommand{\cD}{\mathcal{D}}
\newcommand{\LLS}{L}
\newcommand{\LPLS}{L_p}
\newcommand{\Ldata}{L_{\mathrm{data}}}
\DeclareMathAlphabet{\mathbbl}{U}{bbold}{m}{n}   % blackboard-bold lowercase
\newcommand{\Pp}{P_{\mathbbl{p}}}              % level 1: polynomial
\newcommand{\Pn}{P_{\mathbbl{n}}}              % level 2: network

\DeclareMathOperator{\tr}{tr}

\DeclareMathOperator{\stopgrad}{sg}

\title{Online Automatic Preconditioning for Physics-Informed Training of Neural Operators}
\author{Chang He\thanks{Department of Industrial and Systems Engineering, University of Minnesota. \texttt{hec@umn.edu}} \and Shancong Mou\thanks{Department of Industrial and Systems Engineering, University of Minnesota. \texttt{mou00006@umn.edu}}}
\date{}

\begin{document}
\maketitle

\begin{abstract}
Neural operators learn the solution maps of parametric partial differential equations (PDEs), and their training relies on solver data for supervision.
Purely physics-informed, i.e., label-free, training minimizes the residual of the discretized PDE instead, and one of its major bottlenecks is the ill-conditioning of this loss, under which a small residual is not a small error. Manually designed preconditioners remove this bottleneck for certain PDEs, but they face two challenges: (1) each design is specific to one PDE, and (2) even for a known PDE, a fixed preconditioner cannot follow conditioning that changes with the state. In this paper, we propose an online automatic preconditioning method in which a two-level preconditioner is learned jointly with the neural operator. Unlike offline training approaches, it does not rely on the generalization of a trained neural network to new PDE instances. It is therefore agnostic to the PDE, and it adjusts to state-dependent conditioning without an iterative solver inside the training loop. We demonstrate the method on five PDEs: the Helmholtz, nonlinear diffusion, Burgers, Allen--Cahn and steady Navier--Stokes equations. The learned preconditioner substantially improves label-free training. (1) Where a manually designed preconditioner is available, the learned one performs comparably or better. (2) Where no cheap one exists, it brings label-free training to the accuracy of supervised training. (3) It also lets label-free training truly exploit its unlimited training data, so that it outperforms supervised training in most cases. Overall, this work provides an initial exploration of general-purpose, problem-agnostic and automatic preconditioners for the physics-informed training of neural operators.
\end{abstract}


\section{Introduction}\label{sec:intro}

\subsection{Motivation}\label{subsec:motivation}
Design optimization, inverse problems and uncertainty quantification require solving a parametric partial differential equation (PDE)
\begin{equation}\label{eq:pde}
\cF(u;\rho) = 0
\end{equation}
for many inputs. Here, the input $\rho$ is a function such as a coefficient, a source term or an initial condition, $u$ is the solution field, and $\cF$ collects the differential equation with its boundary and initial conditions.
Neural operators learn the solution map $\rho \mapsto u^\ast(\rho)$ of \eqref{eq:pde} with a single network $u_\theta$ \citep{li2021fourier,lu2021learning,kovachki2023neural}. Once trained, the network returns the solution for a new input with one forward pass, much faster than a numerical solver or a physics-informed neural network (PINN) trained for each instance \citep{raissi2019physics}.
Its training, however, relies on labels, i.e., inputs $\rho$ paired with numerical solutions $u^\ast(\rho)$. Even the physics-informed variants (PINO), which add the residual of the PDE to the loss, keep the labels \citep{li2024physics,wang2021learning}.
\emph{Every label is a PDE solve}, and the training set must be generated again whenever the input distribution, the resolution or the equation changes.

\begin{figure}[t]
\centering
\caption{Label-Free Training Without a Preconditioner}
\label{fig:intro-loss}
\includegraphics[width=\linewidth]{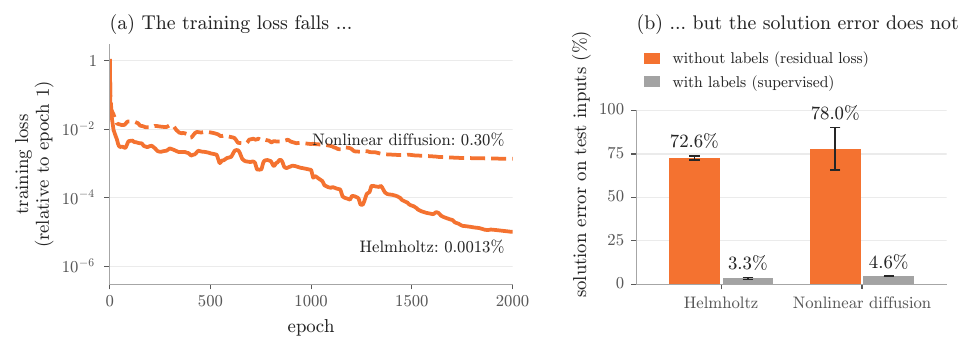}
\notes{Adam on the residual loss \eqref{eq:LLS}, with a fresh batch of inputs at every step. Benchmarks: Helmholtz and nonlinear diffusion of \citet{yang2026derivative} (\Cref{subsec:setup}). (a) Training loss relative to its value in the first epoch (running median over $41$ epochs, geometric mean of three seeds). Labels: value in the last epoch, mean of three seeds. (b) Relative $L^2$ test error of the solution after the last step, without labels (orange) and with supervised training on $512$ labelled inputs (grey). Bars: mean of three seeds. Whiskers: $\pm$ one sample standard deviation.}
\end{figure}

Label-free training removes this cost.
After discretization, \eqref{eq:pde} becomes an algebraic system $R(u;\rho) = 0$ for the vector $u \in \bR^n$ of unknowns. The network $u_\theta$ is then trained on the residual of this system alone,
\begin{equation}\label{eq:LLS}
\min_\theta\; \LLS(\theta) \coloneqq \bE_\rho\, \tfrac12 \norm{R(u_\theta(\rho);\rho)}^2 ,
\end{equation}
whose only data are inputs, which can be sampled at no cost.
Standard optimizers such as Adam \citep{kingma2015adam}, L-BFGS \citep{liu1989limited} and Gauss--Newton methods \citep{muller2023achieving,jnini2024gauss} can make this loss very small.
\emph{A small residual, however, is not a small solution error.}
On two benchmarks of \citet{yang2026derivative}, Adam lowers the residual loss to $0.0013\%$ (Helmholtz) and $0.30\%$ (nonlinear diffusion) of its initial value. The solution error, however, stays at $73\%$ and $78\%$, whereas supervised training with $512$ labels reaches $3.3\%$ and $4.6\%$ (\Cref{fig:intro-loss}).

\emph{The cause is the conditioning of the PDE, not the optimizer.}
Near a solution $u^\ast$, the residual satisfies $R(u) \approx Je$, where $e = u - u^\ast$ denotes the error and $J = \partial_u R$ the Jacobian. The loss thus weighs each component of the error by the square of a singular value of $J$.
Ill-conditioning of this kind is a known obstacle to training PINNs \citep{krishnapriyan2021characterizing,rathore2024challenges,deryck2024operator}.
The following example illustrates how uneven these weights are.

\begin{example}[Conditioning of the 1D Poisson problem]
For $-u'' = f$ on $(0,1)$ with zero boundary values, discretized by central differences with spacing $h$, the Jacobian $J = h^{-2}\operatorname{tridiag}(-1, 2, -1)$ has the discrete sine vectors $s_k$ as eigenvectors, with eigenvalues that range from $\lambda_1 \approx \pi^2$ to $\lambda_n \approx 4h^{-2}$.
For an error $e = \sum_k c_k s_k$,
\begin{equation}\label{eq:poisson}
\tfrac12\norm{Je}^2 = \tfrac12\sum_{k=1}^n \lambda_k^2 c_k^2  \ \text{whereas} \  \tfrac12\norm{e}^2 = \tfrac12\sum_{k=1}^n c_k^2 ,
\end{equation}
i.e., the residual weighs the smoothest component of the error by $\lambda_1^2 \approx \pi^4 \approx 10^2$ and the most oscillatory one by $\lambda_n^2 \approx 16h^{-4}$, which is about $3\times10^8$ on a grid of $64$ cells.
\end{example}

Hence, the residual loss is nearly blind to smooth errors.
Smooth errors, however, are exactly the errors that a neural operator typically makes, since its outputs are smooth.
The situation is even worse for an indefinite operator, such as the Helmholtz operator $-u'' - \omega^2u$ \citep{ernst2012difficult}.
Its eigenvalues $\lambda_k - \omega^2$ can be close to zero, and the corresponding components of the error then leave almost no trace in the residual (\Cref{fig:twolevel}(a)).
Optimizers designed for physics-informed training, such as Newton--CG, natural-gradient and gradient-alignment methods \citep{rathore2024challenges,muller2023achieving,jnini2025dual,wang2025gradient}, make the loss decrease faster, but they do not remove its blindness.
In practice, the network cannot make the residual vanish for every input, so it must accept some errors in order to reduce others.
The loss decides this trade, and its minimizer keeps the errors that the loss weighs least.
The optimizer only determines how fast this minimizer is reached, not where it lies.

\subsection{Preconditioning: A Remedy with Certain Challenges}

A more direct remedy is to precondition the problem rather than the optimizer, i.e., to train on
\begin{equation}\label{eq:LPLS}
\min_\theta\; \LPLS(\theta) \coloneqq \bE_\rho\, \tfrac12 \norm{P\,R(u_\theta(\rho);\rho)}^2 ,  \  P \approx J^{-1},
\end{equation}
which replaces the weights $\lambda_k^2$ in \eqref{eq:poisson} by those of $PJ$, all close to one.
The objective changes, but in operator learning the objective was never the goal: a nonsingular $P$ leaves the predictions with zero loss unchanged. If, in addition, $\norm{I - PJ} \le \delta < 1$, the preconditioned loss and its Gauss--Newton matrix are within a factor $(1\pm\delta)^2$ of those of the supervised loss $\frac12\norm{e}^2$ to first order (\Cref{subsec:linear}).
Ideally, a well-preconditioned loss can approximate the supervised loss without labels, for every network and every optimizer.

Preconditioning the linear systems of PDEs is a mature subject \citep{saad2003iterative,benzi2002preconditioning}, and preconditioned residuals have recently been used to train PINNs and neural operators \citep{liu2024preconditioning,griese2025preconditioned,song2025matrix,he2026frequency,bachmayr2026preconditioning,wen2026preconditioned,yang2026derivative}.
In particular, \citet{yang2026derivative} and \citet{wen2026preconditioned} used manually designed preconditioners to train derivative-informed and physics-informed neural operators, respectively.
Such an approach works well when a good preconditioner is known, as for the Poisson, Allen--Cahn and Stokes equations \citep{wen2026preconditioned}.
However, several challenges still remain: (1) Manually designed preconditioners are usually PDE-specific: each exploits the structure of one class of operators, so every new equation needs a new design. They cannot serve as a general-purpose tool for label-free training. (2) A fixed preconditioner, built once before training, can only remove ill-conditioning that does not depend on the state. Handling state-dependent conditioning is challenging \citep{wen2026preconditioned}. An online solver that recomputes the preconditioner during training can track it \citep{yang2026derivative} but brings much of the cost of offline data generation into training \citep{saad2003iterative,yang2026derivative}. \Cref{sec:review} reviews these works in more detail. The question is therefore broader than the choice of a preconditioner: 
\begin{center}
\emph{Can a general-purpose preconditioner following the Jacobian be learned during operator training?}    
\end{center}

\subsection{Our Approach: Online Automatic Preconditioning}\label{subsec:approach}
Ideally, a good online preconditioner $P$ should approximate the inverse of the residual Jacobian $J$ evaluated at the current prediction, such that $PJ \approx I$. Since the PDE residual admits the local expansion $R = J e + \cO(\norm{e}^2)$ as $e \to 0$, the preconditioned physics loss would then locally approximate the supervised loss, i.e.,
\begin{equation}
    \frac{1}{2}\norm{P R}^2
    \approx \frac{1}{2}\norm{P J e}^2
    \approx \frac{1}{2}\norm{e}^2.
\end{equation}
At first glance, achieving this objective appears to require inverting the Jacobian $J$ at each training step, giving rise to a seemingly circular problem: since $J^{-1}R \approx e$, label-free training would effectively require generating approximate training labels online, reintroducing the very computational burden it seeks to avoid.

\emph{The key observation, however, is that evaluating the quality of a preconditioner does not require inverting the Jacobian.} For any prescribed error vector $e$, a single Jacobian--vector product (JVP) yields $r = Je$, making $(r, e)$ an exact input--output pair for $J^{-1}$. This computational asymmetry between inverting the Jacobian and evaluating the quality of an approximate inverse provides an inexpensive source of supervision signal without requiring labelled PDE solutions. We exploit this asymmetry to learn a preconditioner $P$ online through regression on JVP pairs collected throughout neural operator training, allowing $P$ to track the evolving inverse Jacobian $J^{-1}$. A sufficiently accurate preconditioner would then yield $PR \approx e$ near the solution, thereby transforming the physics loss into a local approximation of the supervised loss.

Drawing on classical multilevel preconditioning methods~\citep{tang2009comparison,xu2017algebraic}, we propose a two-level online preconditioner. Both of its levels are \emph{learned} during training, from JVPs of the residual alone:
\begin{equation}\label{eq:core}
P r \coloneqq \Pp r + \Pn\big(r - J \Pp r\big),  \  I - PJ = (I - \Pn J)(I - \Pp J),
\end{equation}
where $J$ is used only through JVPs.
(1) \emph{Level~1}, $\Pp$, is a polynomial in $J$ that is refitted in closed form at every step and acts as a cheap smoother on the whole space.
(2) \emph{Level~2}, $\Pn$, is a linear U-Net that is trained online by regression on pairs of residuals and white synthetic errors. It acts as a coarse correction on what level~1 leaves, i.e., on smooth components and on directions of eigenvalues close to zero.
The resulting preconditioner needs only the residual, and the same preconditioner serves every PDE, with the same settings except one learning rate. Our main contributions are as follows.

\textit{Methodologically}, we propose a two-level online preconditioner that learns to approximate the inverse Jacobian during neural operator training without requiring labelled solutions. We deliberately make both levels linear in the residual, so that the preconditioner is a matrix for every input and the following guarantees apply. Specifically, if $\norm{I - PJ} \le \delta < 1$, the preconditioned loss vanishes exactly at the solutions of the PDE, and near a solution, both this loss and its Gauss--Newton matrix are within a factor $(1\pm\delta)^2$ of those of supervised training (\Cref{prop:loss-equivalence,prop:gn,prop:minimizers}). To the best of our knowledge, this is the first preconditioner for label-free training of neural operators that is learned rather than designed and needs no training on other PDEs. 

\textit{Empirically}, the same learned preconditioner, with the same settings except one learning rate, serves the Helmholtz, nonlinear diffusion, Burgers, Allen--Cahn and steady Navier--Stokes equations, with condition numbers ranging from $10^2$ to $10^6$. The learned preconditioner substantially improves the performance of label-free training over its unpreconditioned counterpart, achieving performance comparable to or better than that obtained with manually designed preconditioners. We further show that the two-level preconditioner keeps its quality under grid refinement by simply deepening the U-Net with the grid: on the Helmholtz equation, with grids from $33^2$ to $257^2$ points, GMRES preconditioned with it converges in $3$--$4$ iterations on every grid (\Cref{subsec:mesh}).

The rest of the paper is organized as follows. \Cref{sec:formulation} analyzes what the label-free loss measures and introduces two-level preconditioning, \Cref{sec:method} describes how the two levels are learned online, \Cref{sec:experiments} reports the numerical study, and \Cref{sec:conclusion} concludes. \Cref{sec:review} reviews related work in detail.

\section{Preconditioning the Label-Free Loss}\label{sec:formulation}

\textbf{Notation.} $\norm{\cdot}$ is the Euclidean norm and the induced matrix norm, and $\norm{\cdot}_F$ is the Frobenius norm. $\kappa(A) = \sigma_{\max}(A)/\sigma_{\min}(A)$ is the condition number, and $\stopgrad(\cdot)$ is the stop-gradient. The discretization of \eqref{eq:pde} is $R(u;\rho) = 0$ with $u \in \bR^n$, and $u^\ast(\rho)$ denotes its solution. The supervised loss $\Ldata(\theta) = \bE_\rho\frac12\norm{u_\theta(\rho) - u^\ast(\rho)}^2$ needs the solution $u^\ast(\rho)$ for every training input. The label-free losses \eqref{eq:LLS} and \eqref{eq:LPLS} need only $R$. A JVP is a product $Jv$, computed by forward-mode differentiation of $R$ without forming $J$. For a training input $\rho_i$ with prediction $u_i = u_\theta(\rho_i)$, $J_i \coloneqq J(\stopgrad(u_i);\rho_i)$ is the frozen Jacobian.

\begin{assumption}\label{ass:pde}
For every input $\rho$ in the support of the input distribution, $R(\cdot;\rho)$ is continuously differentiable, and at the solution $u^\ast(\rho)$ its Jacobian $J = \partial_uR$ is invertible.
\end{assumption}

Supervised training penalizes the error $e = u - u^\ast$ of a prediction $u = u_\theta(\rho)$ directly, whereas label-free training penalizes its residual $R(u;\rho)$. \emph{What, then, does a residual loss measure in place of the error?}
Near the solution, $R(u;\rho) = Je + \cO(\norm{e}^2)$ with the Jacobian $J$ at $u^\ast$. Let $Q = I$ for the residual loss \eqref{eq:LLS} and $Q = P$ for the preconditioned loss \eqref{eq:LPLS}. The loss $\frac12\norm{QR(u;\rho)}^2$ then sees the error through $\frac12\norm{QJe}^2$ to first order.
Consequently, the loss weighs an error by the factor $\norm{QJe}^2/\norm{e}^2$, which depends on the direction of the error and ranges from $\sigma_{\min}(QJ)^2$ to $\sigma_{\max}(QJ)^2$. Two errors of the same size can thus change the loss by amounts that differ by a factor of up to $\kappa(QJ)^2$.
Without a preconditioner, this factor is $\kappa(J)^2$, and the loss is nearly blind to the errors that $J$ maps to small residuals.
In contrast, a preconditioner with $PJ \approx I$ makes this factor close to one in every direction, and the preconditioned residual then measures the error itself, which \Cref{subsec:linear} makes precise.

\subsection{What a Preconditioner Guarantees}\label{subsec:linear}
Let $P$ be a matrix, which may differ from input to input. \emph{A matrix $P$ that approximately inverts the Jacobian turns the residual loss into the supervised loss to first order}.
Since $R = Je + \cO(\norm{e}^2)$ near the solution, the preconditioned loss sees the error through $\frac12\norm{PJe}^2$. The following three propositions state what a small $\norm{I - PJ}$ then guarantees.

\begin{proposition}\label{prop:loss-equivalence}
If $\norm{I - PJ} \le \delta < 1$, then $(1-\delta)\norm{e} \le \norm{PJe} \le (1+\delta)\norm{e}$ for every $e$. Hence $\frac12\norm{PJe}^2$ lies between $(1-\delta)^2$ and $(1+\delta)^2$ times $\frac12\norm{e}^2$, and $\kappa(PJ) \le \frac{1+\delta}{1-\delta}$.
\end{proposition}
\begin{proof}
$\norm{PJe} \le \norm{e} + \norm{(PJ - I)e} \le (1+\delta)\norm{e}$, and $\norm{PJe} \ge \norm{e} - \norm{(I-PJ)e} \ge (1-\delta)\norm{e}$.
\end{proof}

\begin{proposition}\label{prop:gn}
Let $K = \partial_\theta u_\theta(\rho)$ and $\norm{I - PJ} \le \delta < 1$. The Gauss--Newton matrices of $\frac12\norm{PR}^2$ and of $\frac12\norm{u_\theta - u^\ast}^2$ satisfy $(1-\delta)^2 K^\top K \preceq K^\top J^\top P^\top P J K \preceq (1+\delta)^2 K^\top K$.
\end{proposition}
\begin{proof}
$v^\top K^\top J^\top P^\top PJKv = \norm{PJ(Kv)}^2$; apply \Cref{prop:loss-equivalence} with $e = Kv$.
\end{proof}

\begin{proposition}\label{prop:minimizers}
If $P$ is nonsingular, which holds when $\norm{I - PJ} < 1$, then $\frac12\norm{PR(u;\rho)}^2 = 0$ if and only if $R(u;\rho) = 0$.
\end{proposition}
\begin{proof}
If $\norm{I - PJ} < 1$, then $PJ$ is invertible, hence so is $P$; and $PR = 0$ if and only if $R = 0$ for a nonsingular $P$.
\end{proof}

\noindent
\Cref{prop:minimizers,prop:gn} state the two senses in which replacing \eqref{eq:LLS} by \eqref{eq:LPLS} is both harmless and useful. The preconditioned problem has the same exact solutions. Near them, its curvature is that of supervised training up to a factor $(1\pm\delta)^2$, whatever the network and the optimizer.
Without a preconditioner, in contrast, the Gauss--Newton matrix $K^\top J^\top JK$ carries $\kappa(J)^2$ between the factors of the network. A curvature-aware optimizer can compensate for $J^\top J$ only as far as it can recover it from parameter space, whereas a residual preconditioner removes it before the network enters.
Moreover, when $PJ \approx I$, the gradient of $\frac12\norm{PR}^2$ is approximately that of a supervised loss with the label $u_\theta - PR$ held fixed. This label is one approximate Newton step from $u_\theta$.
Two differences from supervised training remain, and both shrink with the error. For a nonlinear PDE, $R$ is not linear in $e$. Moreover, $P$ can only be built from the Jacobian at the current prediction, which differs from the Jacobian at the unknown solution by $\cO(\norm{e})$.
For a linear PDE such as Helmholtz, both differences vanish. A third difference favours the label-free loss: it needs no solutions, and its inputs can therefore be sampled freely.

What is needed is therefore a $P$ that approximately inverts the Jacobian for every input, at every step and for every PDE, obtained from JVPs alone. \Cref{subsec:idea} builds such a $P$ from two levels, and \Cref{sec:method} learns both of them during training.

\subsection{The Idea of Two-Level Preconditioning}\label{subsec:idea}
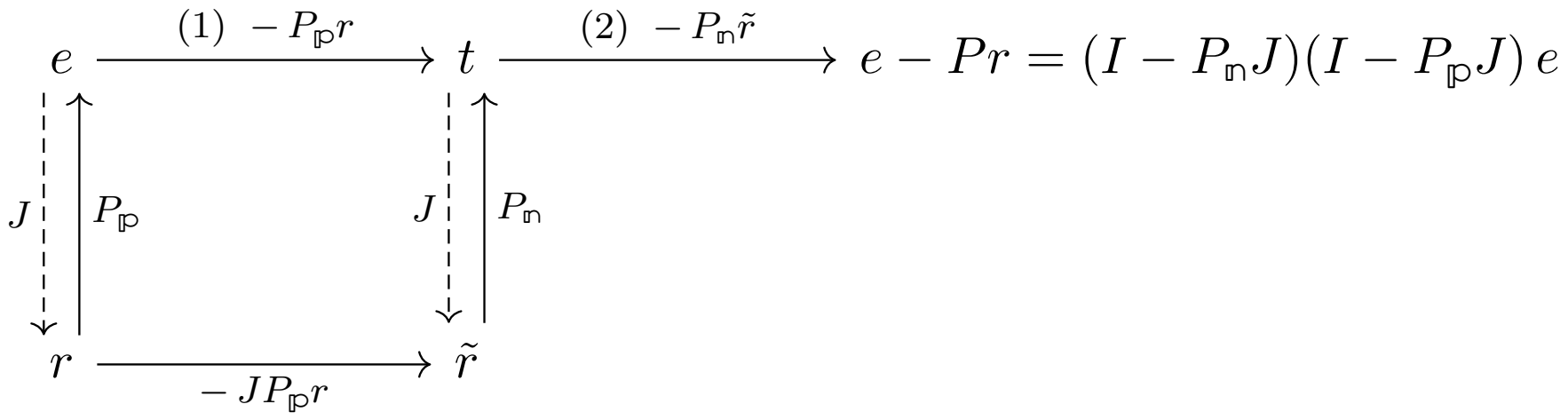
\begin{figure}[t]
\centering
\caption{Two-Level Preconditioning}
\label{fig:idea}
\begin{tikzcd}[column sep=6.5em, row sep=4.2em]
e \arrow[r, "{(1)\;\; -\,\Pp r}"] \arrow[d, dashed, shift right=0.8ex, "J"']
  & t \arrow[r, "{(2)\;\; -\,\Pn\tilde r}"] \arrow[d, dashed, shift right=0.8ex, "J"']
  & e - Pr = (I - \Pn J)(I - \Pp J)\,e \\
r \arrow[r, "{-\,J\Pp r}"'] \arrow[u, shift right=0.8ex, "\Pp"']
  & \tilde r \arrow[u, shift right=0.8ex, "\Pn"']
  &
\end{tikzcd}
\notes{Errors (top row) are never computed, whereas residuals (bottom row) are. The dashed arrows map an error to its residual, i.e., $r = Je$ and $\tilde r = Jt$, and the square commutes. The solid upward arrows are the two levels, which map a residual back to an estimate of the error above it. (1)~Level~1 subtracts its estimate $w = \Pp r$ from $e$ and leaves $t = e - w$, whose residual $\tilde r = r - J\Pp r$ is computed with one JVP. (2)~Level~2 then subtracts its estimate $g = \Pn\tilde r$ from $t$, which leaves $e - Pr$ with $Pr = w + g$.}
\end{figure}

Near a solution, the residual satisfies $r \approx Je$. An ideal preconditioner would recover the error from it, i.e., $Pr \approx e$.
A cheap first preconditioner $\Pp$, however, yields only a partial estimate $w = \Pp r$. The error it leaves, $t = e - w$, cannot be measured, since $e$ is unknown.
\emph{Although $t$ itself is unavailable, its residual can be computed} with a single JVP:
\[
Jt = Je - Jw \approx r - Jw \eqqcolon \tilde r .
\]
This motivates a second preconditioner $\Pn$ that maps $\tilde r$ back to the error it represents, i.e., $\Pn\tilde r \approx t$, which completes the estimate
\begin{equation}\label{eq:twolevel}
e = w + t \approx w + \Pn\tilde r = \Pp r + \Pn(r - J\Pp r) \eqqcolon Pr .
\end{equation}
As illustrated in \Cref{fig:idea}, the error that $P$ leaves follows the same two steps: level~1 leaves $t = (I - \Pp J)e$, and level~2 leaves $(I - \Pn J)t$ of it.
The error propagations of the two levels therefore multiply, as the following proposition states for arbitrary matrices.

\begin{figure}[t]
\centering
\caption{What the Two-Level Preconditioner Changes}
\label{fig:twolevel}
\includegraphics[width=0.84\linewidth]{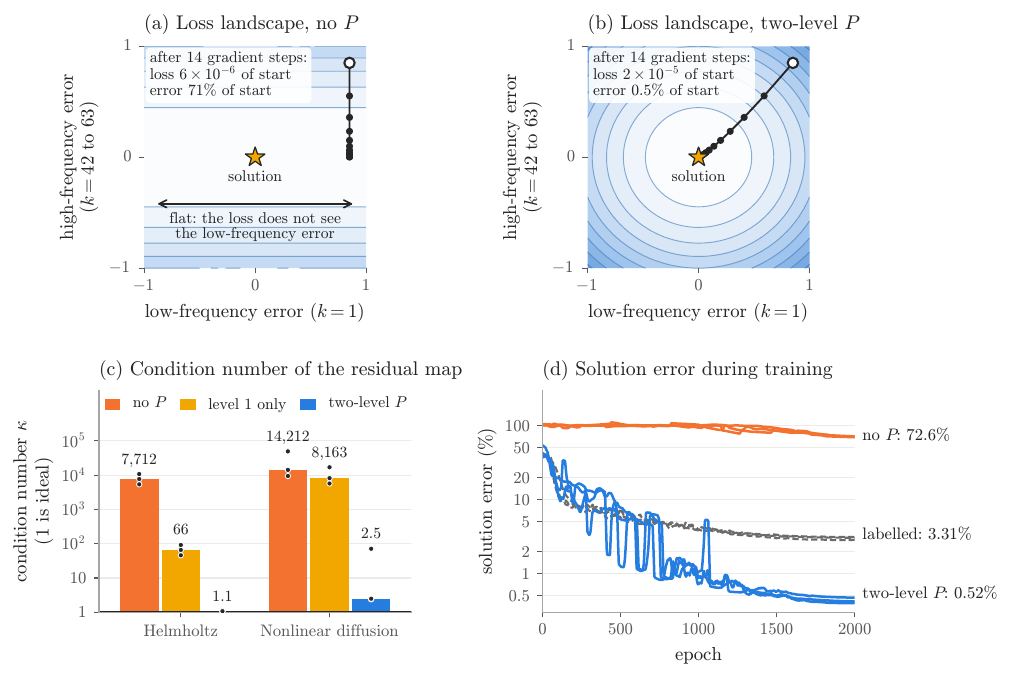}
\notes{(a), (b) The label-free training loss computed on a $61\times61$ grid of fields $u = u^* + \norm{u^*}(a\,z_{\mathrm{low}} + b\,z_{\mathrm{high}})$. It is the mean of $\frac12\norm{Q\,R(u;\rho)}^2$ over $8$ Helmholtz validation inputs, whose reference solutions $u^*$ only place the plane. $z_{\mathrm{low}}$ and $z_{\mathrm{high}}$ are unit-norm errors of the lowest ($k = 1$) and highest ($k = 42$ to $63$) frequencies. $Q = I$ in (a) and the two-level $P$ in (b), as saved at the end of label-free training (seed~0) and held fixed. Each surface is divided by its value at $(0, 1)$. Darker means larger. Dots: $14$ gradient steps of size $0.175$ on the computed loss from the open circle; star: the solution. Without $P$, the loss at $(1, 0)$ is $1.1\times10^{-7}$ of that at $(0, 1)$ (with $P$, $0.87$). The steps lower the loss to $6\times10^{-6}$ of its start and leave $71\%$ of the error (with $P$, $0.5\%$). (c) Condition number $\kappa(QJ)$ at the reference solutions of three training inputs (bars: median; dots: each input), with $Q = I$, $\Pp$ (level~1 only) and $P$. Here $\Pp$ and $P$ are those saved at the end of label-free training (seed~0), with $m = 16$. (d) Validation error during label-free training on Helmholtz with a fresh batch at every step, without $P$ (orange) and with the two-level $P$ (blue). The grey dashed curve is supervised training on $512$ labelled inputs. Three seeds each, running medians over $41$ epochs; labels: mean test error (\Cref{tab:main}).}
\end{figure}

\begin{proposition}\label{prop:twolevel}
For any matrices $\Pp$ and $\Pn$, $P = \Pp + \Pn(I - J\Pp)$ satisfies $I - PJ = (I - \Pn J)(I - \Pp J)$. In particular, $\Pn = 0$ gives $P = \Pp$, and $\Pn = J^{-1}$ gives $P = J^{-1}$.
\end{proposition}
\begin{proof}
$I - PJ = (I - \Pp J) - \Pn J(I - \Pp J) = (I - \Pn J)(I - \Pp J)$; the special cases follow by substitution.
\end{proof}

\noindent
Consequently, a direction of the error is removed if either level removes it, which allows each level to specialize on what the other leaves.
Classically, both levels are designed for the PDE at hand, as in multigrid, domain decomposition and deflation \citep{tang2009comparison}.
We instead learn both levels during training, without labels and from JVPs of the residual alone (\Cref{sec:method}).
Level~1 is a polynomial in $J$ that is refitted in closed form at every step. Level~2 is a linear U-Net that is trained without labels to satisfy $\Pn\tilde r \approx t$. It thus plays the role of a coarse correction, although none of its parts is designed for the PDE.

\textbf{How the two levels share the work.}
Following the two steps of \Cref{fig:idea}, the two levels divide the error as follows.
(1) \emph{Level~1 removes the error that a cheap operator can remove.}
Like the smoother of a multigrid cycle, it acts on the whole spectrum of $J$ at once, but it cannot remove the error where $J$ is nearly singular or badly scaled (\Cref{subsec:level1}).
The benchmarks (\Cref{tab:bench}) contain three such structures: eigenvalues close to zero (the indefinite Helmholtz operator $-\Delta_h - \omega^2e^{2a}$), spectra stretched by coefficients that span orders of magnitude (nonlinear diffusion with coefficient $e^a$), and the widely separated scales of a coupled system (the saddle point of steady Navier--Stokes).
(2) \emph{Level~2 removes the error that level~1 leaves.}
Like the coarse correction, it targets exactly these three structures, which leaves level~1 free to stay cheap.
Since its output layer is initialized at zero, $P = \Pp$ is a working preconditioner from the start, which level~2 then improves as it learns.
\Cref{fig:twolevel} shows the result on Helmholtz: the loss landscape becomes round (panels (a) and (b)), the condition number of the residual map falls sharply (panel (c)), and the solution error falls with the loss (panel (d)).

\textbf{Both levels are linear.} Level~1 is a polynomial in $J$, and level~2 is linear in $\tilde r$, although its weights depend nonlinearly on the input and on the prediction. Consequently, $P$ is a matrix for every input and at every step, and the guarantees of \Cref{subsec:linear} apply to it. Linearity also makes the correction equivariant to the scale of the residual, which varies by orders of magnitude during training.
The condition $\norm{I - PJ} \le \delta < 1$ of these guarantees is not ensured by construction. It is, however, what both levels are trained for: level~1 minimizes $\norm{I - J\Pp}_F^2$, and level~2 the normalized Frobenius error of $P$ (\Cref{prop:weighted}). This is the same error $I - PJ$ that \Cref{prop:loss-equivalence,prop:gn,prop:minimizers} measure in the spectral norm.
\Cref{subsec:mechanism} reports the resulting condition numbers on the benchmarks.

\begin{remark}[A base preconditioner]\label{rem:p0}
Both levels can be built on a base-preconditioned Jacobian $P_0J$, with $P = (\Pp + \Pn(I - P_0J\Pp))P_0$ and $\Pp = p_c(P_0J)$. The base preconditioner $P_0$ must be linear, nonsingular, cheap and independent of the solution. An example is the textbook inverse of the constant-coefficient principal part by a fast transform \citep{bayliss1983iterative,concus1973use,mardal2011preconditioning}. All results of the proposed method use $P_0 = I$, and the method thus needs nothing beyond the residual.
\end{remark}

\section{Learning the Two Levels Online}\label{sec:method}
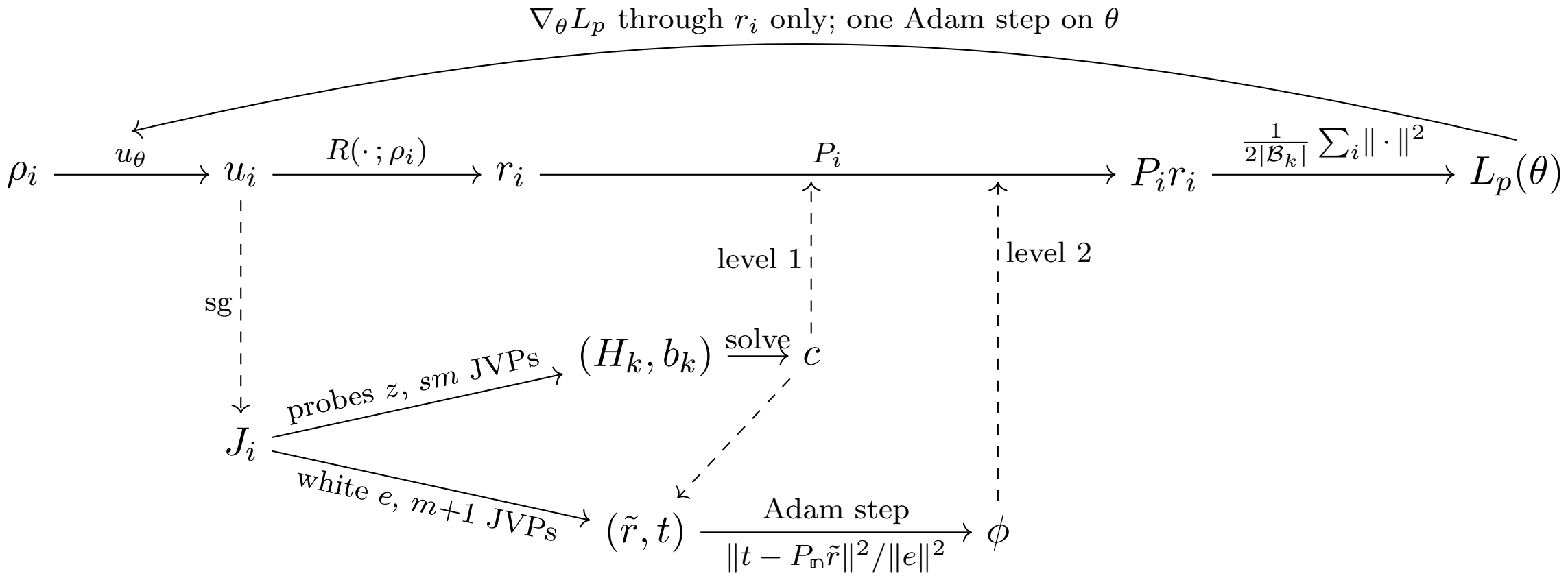
\begin{figure}[t]
\centering
\caption{One Training Step of the Proposed Method}
\label{fig:pipeline}
\begin{tikzpicture}[>={cm to}, lab/.style={font=\scriptsize, inner sep=2pt}]
\node (rho) at (0,0)        {$\rho_i$};
\node (u)   at (2.1,0)      {$u_i$};
\node (r)   at (4.7,0)      {$r_i$};
\node (Pr)  at (11.0,0)     {$P_i r_i$};
\node (L)   at (14.4,0)     {$\LPLS(\theta)$};
\draw[->] (rho) -- node[lab, above]{$u_\theta$} (u);
\draw[->] (u) -- node[lab, above]{$R(\cdot\,;\rho_i)$} (r);
\draw[->] (r) -- node[lab, above]{$P_i$} (Pr);
\draw[->] (Pr) -- node[lab, above]{$\frac{1}{2|\cB_k|}\sum_i\norm{\,\cdot\,}^2$} (L);
\coordinate (in1) at (7.6,-0.07);
\coordinate (in2) at (9.4,-0.07);
\node (J)   at (2.1,-2.6)   {$J_i$};
\draw[->, dashed] (u) -- node[lab, left]{$\stopgrad$} (J);
\node (H)   at (6.0,-1.75)  {$(H_k, b_k)$};
\node (c)   at (7.6,-1.75)  {$c$};
\draw[->] (J) -- node[lab, above, sloped, pos=0.5]{probes $z$, $sm$ JVPs} (H);
\draw[->] (H) -- node[lab, above]{solve} (c);
\draw[->, dashed] (c) -- node[lab, left]{level 1} (in1);
\node (T)   at (6.0,-3.45)  {$(\tilde r, t)$};
\node (phi) at (9.4,-3.45)  {$\phi$};
\draw[->] (J) -- node[lab, below, sloped, pos=0.5]{white $e$, $m{+}1$ JVPs} (T);
\draw[->, dashed] (c) -- (T);
\draw[->] (T) -- node[lab, above]{Adam step} node[lab, below]{$\norm{t - \Pn\tilde r}^2/\norm{e}^2$} (phi);
\draw[->, dashed] (phi) -- node[lab, right, pos=0.78]{level 2} (in2);
\draw[->] (L.north) to[out=167, in=13] node[lab, above]{$\nabla_\theta\LPLS$ through $r_i$ only; one Adam step on $\theta$} ($(rho)!0.5!(u) + (0,0.42)$);
\end{tikzpicture}
\notes{The top row is the computational graph of the loss on the minibatch $\cB_k$, through which Adam trains $\theta$. Here, $P_i$ denotes the two-level preconditioner of \Cref{fig:idea} at sample $i$, applied with $m$ JVPs and one U-Net pass. The middle row refits level~1 in closed form from random probes at the frozen Jacobians $J_i = J(\stopgrad(u_i);\rho_i)$, which are accessed only through JVPs. The bottom row trains level~2 by one Adam step on regression pairs $(\tilde r, t)$, with $t = e - \Pp J_ie$ and $\tilde r = J_it$. These pairs are generated from white synthetic errors $e$ and kept in a ring buffer of $1024$ pairs. Dashed arrows carry no gradient from the loss. In particular, neither $c$ nor $\phi$ is trained by it, and nothing in the step depends on the PDE beyond its residual.}
\end{figure}

This section describes how the two levels of \Cref{subsec:idea} are learned during training. \Cref{fig:pipeline} shows one training step, and \Cref{alg:train} summarizes the loop.
Three learners run side by side: the neural operator $u_\theta$ is trained by Adam on the preconditioned residual, level~1 is refitted in closed form, and level~2 is trained by its own regression. Only $\theta$ receives gradients from the loss.
Before training, level~1 is fitted and level~2 is pretrained on synthetic errors at the initial predictions of $512$ inputs, without labels. During training, level~2 draws its regression pairs from a ring buffer that is renewed with pairs at the current states.
\Cref{subsec:level1,subsec:level2} describe level~1 and level~2.

\begin{algorithm}[b]
\caption{Label-Free Training with Two-Level Online Preconditioning}
\label{alg:train}
\begin{algorithmic}[1]
\Require residual $R$; input sampler; network $u_\theta$
\State Pretraining: refit $p_c$ at the initial predictions; $2000$ Adam steps of level~2 on \eqref{eq:gobj} \Comment{no labels}
\For{$k = 0, 1, 2, \ldots$}
    \State fresh minibatch $\cB_k$; \ $u_i \gets u_\theta(\rho_i)$, \ $r_i \gets R(u_i;\rho_i)$; \ $J_i \gets J(\stopgrad(u_i);\rho_i)$ \Comment{$J_i$ via JVPs}
    \State Level 1: probes $\to$ \eqref{eq:rls} $\to$ $c$ \Comment{$sm$ JVPs, one $m\times m$ solve}
    \State Level 2: every $8$ steps, push new pairs $(\tilde r, t)$ at the states of $\cB_k$; one Adam step on \eqref{eq:gobj}
    \State $w_i \gets p_c(J_i) r_i$; \ $Pr_i \gets w_i + \Pn(r_i - J_i w_i;\rho_i,\stopgrad(u_i))$
    \State $\theta \gets \textsc{Adam}\big(\theta, \nabla_\theta \frac{1}{2|\cB_k|}\sum_i \norm{Pr_i}^2\big)$ \Comment{$c$, $\phi$ fixed}
\EndFor
\end{algorithmic}
\end{algorithm}

For a PDE with several fields, the loss weights each field as the benchmark's labelled loss does; on Navier--Stokes, the velocity components have weight $1$ and the pressure $0.05$. The synthetic errors are not weighted. \Cref{app:hyper} gives the implementation details and all settings, which are the same for every PDE except where stated.

\subsection{Level 1: A Polynomial Fitted in Closed Form}\label{subsec:level1}
Level~1 approximates the inverse of the Jacobian by a polynomial in it, i.e., $\Pp = p_c(J) \approx J^{-1}$, where $p_c$ has degree $m-1$ and coefficients $c \in \bR^m$.
A polynomial suits label-free training, since it needs nothing but JVPs: $p_c(J)r$ is a linear combination of $r, Jr, \ldots, J^{m-1}r$, which cost $m-1$ JVPs, and $J$ is never formed.
What any choice can achieve follows from the action of the polynomial on the eigenvectors of $J$.
For every eigenpair $(\lambda, v)$, $(I - p_c(J)J)v = (1 - \lambda p_c(\lambda))v$, where $\lambda$ may be complex when $J$ is nonsymmetric. Hence, the error left in each eigendirection is scaled by the factor $1 - \lambda p_c(\lambda)$.
A polynomial of moderate degree can make this factor small where the eigenvalues are bounded away from zero, but not for eigenvalues close to zero, for which $1 - \lambda p_c(\lambda) \approx 1$ for every bounded $p_c$.
A higher degree is no remedy at an acceptable cost. Even for a symmetric positive definite $J$, a fixed accuracy on the whole spectrum would take $m = \cO(\sqrt{\kappa(J)}\log(1/\eps))$ terms \citep{saad2003iterative}, i.e., hundreds of JVPs per sample with $\kappa(J)$ up to $6\times10^5$ (\Cref{tab:bench}). No degree suffices for eigenvalues close to zero.
Level~1 therefore keeps a moderate degree and the role of a cheap smoother, and it leaves the three structures of \Cref{subsec:idea} to level~2.

\textbf{Chebyshev basis.}
The monomial basis $r, Jr, J^2r, \ldots$ is a poor choice, since its terms grow like powers of the largest eigenvalue and soon become nearly parallel, which leaves the coefficients ill-determined.
We therefore use the Chebyshev polynomials of the first kind, the classical basis of polynomial preconditioners \citep{johnson1983polynomial,saad1985practical}. They are defined by $T_0(x) = 1$, $T_1(x) = x$ and $T_{j+1}(x) = 2xT_j(x) - T_{j-1}(x)$, and they satisfy $|T_j(x)| \le 1$ on $[-1, 1]$ for every $j$.
To place the spectrum where this bound holds, let $\beta$ bound the spectrum of $J$ from above. The shift $X = \frac2\beta J - I$ then maps $[0, \beta]$ onto $[-1, 1]$, and level~1 takes the form
\begin{equation}\label{eq:cheb}
p_c(J) = \sum_{j=0}^{m-1} c_j T_j(X),  \  X = \tfrac2\beta J - I .
\end{equation}
\Cref{app:hyper} describes how $\beta$ is estimated and kept valid during training.

\textbf{The least-squares problem.}
The coefficients should make $p_c(J)$ close to an inverse of $J$, and we therefore choose them to minimize the inverse-consistency error $\norm{I - Jp_c(J)}_F^2$.
This norm cannot be computed without forming $J$. Random probes, however, estimate it without bias, since $\bE\norm{Ez}^2 = \norm{E}_F^2$ for $z \sim \mathcal N(0, I)$ and any matrix $E$ \citep{hutchinson1990stochastic}.
For a single probe, the coefficients enter linearly,
\[
\norm{z - Jp_c(J)z}^2 = \norm{z - Vc}^2,  \  V = \bigl[\,JT_0(X)z,\ \ldots,\ JT_{m-1}(X)z\,\bigr] \in \bR^{n\times m},
\]
i.e., fitting $c$ is a linear least-squares problem with the design matrix $V$, whose columns are the basis vectors $T_j(X)z$ multiplied by $J$.
Since $J = \frac\beta2(X + I)$, each column is a combination of neighbouring basis vectors, which allows the three-term recurrence to build all columns at once.

\begin{lemma}\label{lem:recurrence}
Let $Y_0 = z$, $Y_1 = Xz$ and $Y_{j+1} = 2XY_j - Y_{j-1}$. Then $Y_j = T_j(X)z$, $JY_0 = \frac\beta2(Y_1 + Y_0)$ and $JY_j = \frac\beta2(\frac12(Y_{j+1} + Y_{j-1}) + Y_j)$ for $j \ge 1$. All $m$ columns of $V$ thus come from the $m$ JVPs that compute $Y_1, \ldots, Y_m$.
\end{lemma}
\begin{proof}
The three-term recurrence of $T_j$, and $J = \frac\beta2(X + I)$ with $XY_j = \frac12(Y_{j+1} + Y_{j-1})$ for $j \ge 1$.
\end{proof}

\noindent
With $z = r$, the same recurrence also applies level~1 to a residual, i.e., $p_c(J)r = \sum_j c_jY_j$, with $m - 1$ JVPs.

\textbf{Estimating the coefficients online.}
One polynomial serves all inputs, and its coefficients are therefore fitted to the Jacobians of many samples, with a few new probes at every step.
At step $k$, $s$ probes $z_{k,1},\ldots,z_{k,s}$ are drawn, each paired with the frozen Jacobian of one sample drawn at random from the current minibatch of the neural operator. The design matrix $V_{k,l}$ of probe $z_{k,l}$ is assembled from $m$ JVPs with that Jacobian (\Cref{lem:recurrence}).
The coefficients then solve the weighted ridge least-squares problem
\begin{equation}\label{eq:rls-obj}
c_k = \argmin_{c\in\bR^m}\; \sum_{\tau\le k}\gamma^{k-\tau}\sum_{l=1}^{s}\norm{z_{\tau,l} - V_{\tau,l}c}^2 + \varrho_k\norm{c}^2 ,
\end{equation}
which fits the inverse-consistency error to all probes drawn so far. Here, the forgetting factor $\gamma \in (0,1]$ discounts the probes of earlier steps, whose Jacobians are older. The coefficient $\varrho_k > 0$ of the ridge penalty keeps the solve stable.
Problem \eqref{eq:rls-obj} admits a cheap recursive solution, namely recursive least squares,
\begin{equation}\label{eq:rls}
H_k = \gamma H_{k-1} + \textstyle\sum_l V_{k,l}^\top V_{k,l},  \  b_k = \gamma b_{k-1} + \textstyle\sum_l V_{k,l}^\top z_{k,l},  \  c_k = (H_k + \varrho_k I)^{-1} b_k ,
\end{equation}
which stores no past probes but only $H_k \in \bR^{m\times m}$ and $b_k \in \bR^m$, and which adds $s$ updates of rank $m$ and one $m\times m$ solve per step.
For a fixed $J$, $\gamma = 1$ and a constant ridge $\varrho_k \equiv \varrho$, $c_k$ converges almost surely to the minimizer of $\norm{I - Jp_c(J)}_F^2$ (\Cref{prop:rls}, \Cref{app:proofs}).
During training, however, $J$ depends on the prediction whenever the PDE is nonlinear, and it therefore drifts as the network trains.
The forgetting factor $\gamma < 1$ lets the polynomial follow this drift. For a Jacobian that does not depend on the prediction, as on Helmholtz, it only limits how many past probes the fit averages over.

\subsection{Level 2: A Linear U-Net Learned Without Labels}\label{subsec:level2}
Level~2 is the map $\Pn$ of \eqref{eq:twolevel}, which takes the residual $\tilde r = r - Jw$ of the error $t = e - w$ left by level~1 back to that error.
Since the Jacobian, and hence this map, changes with the input and with the prediction, $\Pn$ receives both as context:
\begin{equation}\label{eq:learned}
Pr = w + \Pn(\tilde r;\ \rho, u),  \  w = \Pp r,  \  \tilde r = r - J w .
\end{equation}
Here, $\Pn$ is linear in $\tilde r$, whereas its weights depend nonlinearly on the context $\rho$ and $u$. No gradient of the training loss flows through the context.

\textbf{Training without labels.}
Level~2 cannot be trained on the training loss, whose minimum over $P$ is attained at $P = 0$, and it therefore needs its own data.
\emph{For a synthetic error, however, the error that $P$ leaves is known exactly}. If $e$ is known by construction, $m + 1$ JVPs give $r = Je$, $t = e - \Pp Je$ and $\tilde r = Jt$, and then $(I - PJ)e = t - \Pn(\tilde r)$.
Based on this identity, we train level~2 by the regression
\begin{equation}\label{eq:gobj}
\min_\phi\; \bE_\rho\,\bE_{e\sim\cD}\; \frac{\norm{t - \Pn(\tilde r;\rho,u)}^2}{\norm{e}^2},  \  t = e - \Pp J e, \  \tilde r = J t ,
\end{equation}
where $\phi$ denotes the weights of the U-Net and $\cD$ the distribution of the synthetic errors.
This regression uses no solution of the PDE and as many pairs $(\tilde r, t)$ as needed, and the following proposition shows what it minimizes.

\begin{proposition}\label{prop:weighted}
Fix an input $\rho$, let $E = I - PJ$ denote the error of the preconditioner at this input, and let the synthetic errors satisfy $\norm{e}^2 = n$ and have second moment $\Sigma = \bE[ee^\top]$.
Then, for this input, the inner expectation over $e$ in \eqref{eq:gobj} equals
\begin{equation*}
\frac1n\,\bE_e\norm{Ee}^2 = \frac1n\norm{E\Sigma^{1/2}}_F^2 ,
\end{equation*}
i.e., the regression minimizes the error of $P$, weighted in each direction by how strongly the synthetic errors are present in it. In particular:
\begin{enumerate}[label=(\roman*)]
\item for white errors, $\Sigma = I$, the objective is $\frac1n\norm{I - PJ}_F^2$, the normalized Frobenius error of $P$, which weighs all directions equally;
\item if $\Sigma$ is nonsingular, i.e., the synthetic errors cover every direction, and $\Pn$ ranges over all matrices, the objective vanishes only at $P = J^{-1}$;
\item if the range of $\Sigma$ is a subspace $V$, i.e., the synthetic errors lie in $V$, the objective vanishes exactly when $PJv = v$ for all $v \in V$, and it does not constrain $P$ outside $V$.
\end{enumerate}
\end{proposition}
\begin{proof}
Since $t - \Pn(\tilde r) = Ee$, the objective is $\frac1n\bE\norm{Ee}^2$, and $\bE\norm{Ee}^2 = \tr(E\Sigma E^\top) = \norm{E\Sigma^{1/2}}_F^2$; (i) is the case $\Sigma = I$, and (ii) and (iii) follow because the objective vanishes if and only if $E\Sigma^{1/2} = 0$, and $\Pn = J^{-1}$ attains it by \Cref{prop:twolevel}.
\end{proof}

\noindent
\textbf{Which errors.}
With unlimited capacity, the choice of the synthetic errors would not matter, since every distribution that covers all directions leads to $J^{-1}$ (\Cref{prop:weighted}(ii)).
A network of limited capacity, in contrast, cannot reach zero, and the distribution then decides where it spends its capacity.
We therefore train level~2 on white errors, $e = \sqrt n\, z/\norm{z}$ with $z \sim \mathcal N(0, I)$, for every PDE. Level~2 thus minimizes the normalized Frobenius error of $P$ (\Cref{prop:weighted}(i)), which presumes nothing about where the errors of the network lie.
A structured distribution, such as smooth fields that resemble the errors of the network, would instead spend more capacity on chosen directions. It would, however, leave the directions that it weighs little nearly unconstrained (\Cref{prop:weighted}(iii)), and there level~2 can make the error larger than level~1 alone.

\textbf{Network.}
The operator that level~2 approximates is global, and the error after level~1 is dominated by smooth components, as after the smoother of a multigrid cycle.
A U-Net \citep{ronneberger2015unet} is a natural architecture for such an operator, for two reasons. First, it has the structure of a multigrid V-cycle \citep{he2019mgnet}: restriction by strided convolutions, smoothing on each level, prolongation by transposed convolutions, and skip connections. Second, it is linear in its input when its signal path has neither biases nor activations.
Specifically, $\Pn$ is such a gated linear U-Net with five levels on the grid of each benchmark. Each level of its signal path is multiplied by a gate computed from a nonlinear encoder of the context, which makes the linear map depend on the input.
The context consists of the PDE input, the coordinates and, when $J$ depends on the state, the normalized prediction. The fields of the residual are the channels of the signal path.
The input of the signal path is divided by its root mean square and the output is multiplied by it, which keeps $\Pn$ linear. The output layer starts at zero (\Cref{subsec:idea}).
The network has about $0.63$M parameters, fewer than the neural operator it serves ($1.06$M on Helmholtz, $2.37$M on Navier--Stokes). It has the same architecture for every PDE and the same settings, except for its online learning rate (\Cref{tab:hyper}).

\section{Numerical Study}\label{sec:experiments}
In this section, we evaluate the proposed method on the five benchmark PDEs of \citet{yang2026derivative}, guided by three questions: \textbf{(Q1)} Does label-free training with the two-level preconditioner reach the accuracy of supervised training when its inputs are sampled freely? \textbf{(Q2)} Does the preconditioner keep its quality when the grid is refined? \textbf{(Q3)} What does the preconditioner cost?
After the setup (\Cref{subsec:setup}), \Cref{subsec:results} first validates the conditioning mechanism and then answers Q1, Q2 and Q3 in turn.

\subsection{Experimental Setup}\label{subsec:setup}
\textbf{Benchmarks.} We use the five PDEs of \citet{yang2026derivative} with their code, data and discretizations (\Cref{tab:bench}; details in \Cref{app:details}). Each of them maps an input function, namely a coefficient, a forcing or an initial condition, to the solution.
Our residual $R$ is the discrete system that generated the reference solutions. On the two time-dependent problems, its exact root differs from the reference by $0.016\%$ (Burgers) and $0.011\%$ (Allen--Cahn), far below the errors we report.
The condition numbers of the Jacobians range from $380$ to $6.1\times10^5$.
The labelled method uses the $N = 512$ training inputs of the benchmark. The label-free methods draw fresh inputs from the benchmark's own samplers, with seeds disjoint from those of the training, validation and test sets. On Helmholtz, whose sampler rejects some inputs, they draw from a pool of $16{,}384$ such inputs.
All methods are evaluated on the same $128$ test inputs.

\begin{table}[t]
\centering\footnotesize
\caption{Benchmark PDEs}
\label{tab:bench}
\setlength{\tabcolsep}{3pt}
\begin{tabular}{l l l r l r r}
\toprule
PDE & map & discretization & $n$ & Jacobian & $\kappa(J)$ & $\kappa(\Pp J)$ \\
\midrule
Helmholtz & $a \mapsto u$ & FD, $65^2$ & 3{,}969 & symmetric indefinite & $4.6\times10^{3}$ & 39 \\
Nonlinear diffusion & $a \mapsto u$ & FD, $65^2$ & 3{,}969 & nonsymmetric, $e^a$ & $2.0\times10^{4}$ & 270 \\
Burgers 1D & $f(t) \mapsto u(x,t)$ & FD, $128 \times 200$ & 25{,}600 & non-normal, space--time & 380 & 63 \\
Allen--Cahn 1D & $a \mapsto u(x,t)$ & spectral, $128 \times 39$ & 4{,}992 & space--time, state-dep. & 520 & 61 \\
Navier--Stokes & $\mathbf f \mapsto (\mathbf u, p)$ & FD, $64^2$ & 11{,}532 & saddle point & $6.1\times10^{5}$ & $7.5\times10^{3}$ \\
\bottomrule
\end{tabular}
\notes{The five PDEs of \citet{yang2026derivative}. FD: finite differences; $n$: unknowns of the residual per input. $\kappa(J)$ and $\kappa(\Pp J)$: at the reference solution of the first validation input, with level~1 alone ($m = 16$) fitted offline in $300$ updates at the reference solutions of the first $8$ validation inputs. \Cref{subsec:mechanism} reports them at three training inputs, with the $\Pp$ saved at the end of a training run, which was fitted at the predictions of the network.}
\end{table}

\textbf{Methods.} We compare four methods, all of which train the Fourier neural operator of the benchmark and differ only in the loss, the inputs and the batch (\Cref{tab:protocol}).
\begin{enumerate}[leftmargin=1.6em,label=\arabic*.]
\item \textbf{Labelled}: supervised training on $N = 512$ inputs and their reference solutions, which costs $512$ PDE solves. This is the ``Pure FNO'' of \citet{yang2026derivative}, run with their scripts and the cosine schedule of \Cref{tab:protocol}.
\item \textbf{No $P$}: label-free training on the unpreconditioned residual \eqref{eq:LLS}, with the same fresh inputs and batches as the proposed method.
\item \textbf{Fixed $P$}: label-free training on \eqref{eq:LPLS} with a fixed preconditioner that is designed for the PDE and built before training, in the spirit of \citet{wen2026preconditioned}.
On Helmholtz and nonlinear diffusion, $P$ is the inverse of the discrete Laplacian $-\Delta_h$, applied exactly by sine transforms. On Navier--Stokes, it is the block preconditioner of \citet{wen2026preconditioned}, $P^\top P = \operatorname{diag}(A^{-1}, A^{-1}, \omega_S\mu I)$ with $A = -\mu\Delta_h$. Its weight is $\omega_S = 16$, the value of \citet{wen2026preconditioned}.
This method needs to know the PDE, namely its principal part, its block structure and a fast solver for them. We know of no such design for Burgers and Allen--Cahn and therefore do not run it there.
\item \textbf{Two-level $P$} (ours): label-free training on the preconditioned residual \eqref{eq:LPLS} with the method of \Cref{sec:formulation,sec:method}. Level~2 is trained on white errors, and several fields carry field weights. The online learning rate of level~2 is chosen per PDE from two values on the validation error (\Cref{app:hyper}).
\end{enumerate}

\textbf{Protocol and metric.} A label-free method needs no solutions, and it therefore draws a fresh batch from the input distribution at every step. Over a run, it sees far more distinct inputs than the labelled method.
It takes the same number of steps, with the same optimizer settings and schedule, as the labelled method of \citet{yang2026derivative}. Its batch is the largest that fits on a $48$\,GB GPU with the two-level preconditioner, except on Navier--Stokes, where it is the labelled batch of $32$.
All methods use a cosine learning-rate schedule from $10^{-3}$ to $10^{-5}$. The labelled method selects its checkpoint on the validation error, and the label-free methods are evaluated with the model after the last step.

\begin{table}[t]
\centering\footnotesize
\caption{Training Protocol}
\label{tab:protocol}
\setlength{\tabcolsep}{4pt}
\begin{tabular}{>{\raggedright\arraybackslash}p{0.24\linewidth} >{\raggedright\arraybackslash}p{0.68\linewidth}}
\toprule
network & the FNOs of the benchmark, with $4$ Fourier layers and width $32$ on every PDE: $8$ modes per direction on the spatial grid (Helmholtz, nonlinear diffusion; $1.06$M parameters); $12$ modes per direction on the space--time grid (Burgers and Allen--Cahn, $2.37$M) or on the spatial grid (Navier--Stokes, $2.37$M) \\
labelled method & $N = 512$ inputs with solutions, batch $32$ \\
label-free methods & a fresh batch at every step: $2048$ (Helmholtz, nonlinear diffusion), $256$ (Burgers), $1024$ (Allen--Cahn), $32$ (Navier--Stokes) \\
training length & $16$ steps per epoch; $2000$ epochs ($1500$ Allen--Cahn, $5000$ Navier--Stokes) \\
optimizer & Adam, rate $10^{-3}$, gradient clipping at $1$, cosine schedule to $10^{-5}$ \\
model selection & labelled: validation error; label-free: model after the last step \\
test set; seeds & $128$ inputs; $0$, $1$, $2$ \\
\bottomrule
\end{tabular}
\notes{The protocol of \citet{yang2026derivative}, with free inputs for the label-free methods. All methods share everything not listed as differing.}
\end{table}

\begin{definition}[Relative test error]\label{def:err}
Consider a model $u_\theta$ and the test inputs $\rho_1,\ldots,\rho_{128}$ with reference solutions $u^\ast(\rho_j)$. The relative test error is the relative $L^2$ error $\norm{u_\theta(\rho_j) - u^\ast(\rho_j)}/\norm{u^\ast(\rho_j)}$, aggregated over the test inputs as in the evaluation code of the benchmark and expressed in percent. On Navier--Stokes, it is the error of the velocity unless the pressure is named.
\end{definition}

\noindent
We report the average and the sample standard deviation of this error over seeds $0$, $1$ and $2$ unless stated otherwise, and validation curves use held-out inputs.

\subsection{Results}\label{subsec:results}

\subsubsection{Empirical Validation of the Conditioning Mechanism}\label{subsec:mechanism}
Before turning to the accuracy, we check the mechanism of \Cref{sec:intro} on Helmholtz and nonlinear diffusion, i.e., that the residual loss is nearly blind to most of the error and that the two-level preconditioner repairs this.
To this end, we sort errors into ten frequency bands, from the smoothest to the most oscillatory (\Cref{app:details}). For band-limited random errors $z$ of band $b$, we call
\begin{equation}\label{eq:weight}
\mu_b(Q) \coloneqq \operatorname*{med}_z \frac{\norm{QJz}^2}{\norm{z}^2}
\end{equation}
the \emph{weight} of band $b$ in the loss, where $Q = I$, $\Pp$ or $P$, and $\max_b\mu_b/\min_b\mu_b$ the \emph{spread} of the weights. The supervised loss has $\mu_b = 1$ in every band, and by \Cref{prop:loss-equivalence}, every $P$ with $\norm{I - PJ} \le \delta < 1$ has $(1-\delta)^2 \le \mu_b(P) \le (1+\delta)^2$. The weights need JVPs only and no labels.
We measure them at the end of label-free training with the two-level preconditioner (seed~0), without labels (\Cref{fig:nld}).
Without $P$, the weight of the lowest frequency band relative to that of the highest is $10^{-6.7}$ on Helmholtz and $10^{-5.3}$ on nonlinear diffusion. Yet the three lowest bands hold $75\%$ of the Helmholtz error and $66\%$ of the nonlinear diffusion error (measured with labels, for this diagnosis only). The unpreconditioned loss is thus nearly blind to most of the error.
With level~1 alone, these ratios are $10^{-2.8}$ and $10^{-5.1}$, and with both levels, the spread of the band weights falls to $1.16$ and $2.8$.
The condition numbers at the reference solutions of three training inputs agree (\Cref{fig:twolevel}(c) and its notes). The condition number $\kappa(J)$ is $5392$--$10756$ on Helmholtz and $9434$--$49360$ on nonlinear diffusion. Level~1 lowers it to $46$--$92$ and $5713$--$16987$, and both levels lower it to $1.06$--$1.07$ and $2.4$--$71$.

\subsubsection{Accuracy Against Supervised Training}\label{subsec:exp-main}
\Cref{tab:main} reports the test errors, and \Cref{fig:twolevel}(d) and \Cref{fig:nld}(c) show the validation errors during training.
With the two-level preconditioner, label-free training is substantially more accurate than without it on all five benchmarks.
Moreover, it is more accurate than supervised training with $512$ labels on Helmholtz, nonlinear diffusion, Burgers and Allen--Cahn, and in the Navier--Stokes velocity.
The Navier--Stokes pressure is the exception. Its error is $13.4\%$ ($3.3$) with the two-level $P$, against $2.70\%$ ($0.02$) with labels (Welch's $t$-test, $p = 0.03$), and it varies more across seeds.

\begin{table}[t]
\centering\footnotesize
\caption{Test Error of the Proposed and Benchmark Methods}
\label{tab:main}
\setlength{\tabcolsep}{5pt}
\begin{tabular}{l c c c c}
\toprule
& labelled & \multicolumn{3}{c}{label-free, free inputs} \\
\cmidrule(lr){2-2}\cmidrule(lr){3-5}
Test error (\%) $\downarrow$ & $N = 512$ & no $P$ & fixed $P$ & two-level $P$ (ours) \\
\midrule
Helmholtz & 3.31 (0.49) & 72.56 (1.25) & 0.582 (0.077) & \textbf{0.518 (0.086)} \\
Nonlinear diffusion & 4.60 (0.09) & 77.96 (12.17) & 2.25 (0.09) & \textbf{0.826 (0.013)} \\
Burgers 1D & 0.520 (0.018) & 1.105 (0.067) & -- & \textbf{0.215 (0.029)} \\
Allen--Cahn 1D & 0.848 (0.013) & 0.687 (0.015) & -- & \textbf{0.162 (0.018)} \\
Navier--Stokes, velocity & 0.574 (0.004) & 1.143 (0.012) & 0.275 (0.005)$^\dagger$ & \textbf{0.212 (0.008)} \\
Navier--Stokes, pressure & \textbf{2.70 (0.02)} & 33.47 (0.14) & 22.69 (0.13)$^\dagger$ & 13.43 (3.34) \\
\bottomrule
\end{tabular}
\notes{Entries are given as mean (sample standard deviation) of the relative test error (\Cref{def:err}) over three seeds. Bold: the lowest mean in each row. On Navier--Stokes, the velocity and pressure errors are those of the same models. All methods use a cosine learning-rate schedule from $10^{-3}$ to $10^{-5}$. The labelled method trains on $512$ inputs with reference solutions, using the code released by \citet{yang2026derivative}. The label-free methods use no reference solutions and draw a fresh batch of inputs at every step (\Cref{tab:protocol}). The fixed $P$ is a preconditioner designed for each PDE (\Cref{subsec:setup}); we know of no such design for Burgers and Allen--Cahn. The online learning rate of level~2 is chosen per PDE on the validation error (\Cref{tab:glr}). $^\dagger$: The weight of the block preconditioner is $\omega_S = 16$, the value of \citet{wen2026preconditioned}. The benchmark's FNO for Allen--Cahn gives different outputs with different FFT libraries, so all Allen--Cahn errors are computed on the CPU.}
\end{table}

The benchmark methods fall short for different reasons.
The unpreconditioned residual is informative only where the spectrum is mild, as on Burgers and Allen--Cahn with $\kappa(J) \le 520$ (\Cref{tab:bench}). On Helmholtz and nonlinear diffusion, its loss becomes very small while the smooth error remains (\Cref{fig:intro-loss}).
Supervised training does not suffer from the conditioning of the PDE, but it sees only $512$ inputs, each of which costs a PDE solve.
Free inputs alone, however, do not explain the gains of the proposed method, since the unpreconditioned method sees exactly the same inputs.

\textbf{Fixed preconditioners designed for the PDE.}
A fixed $P$ also removes the blindness of the residual if it is designed for the PDE~\citep{wen2026preconditioned}.
On Navier--Stokes, the block preconditioner reaches a velocity error of $0.275\%$ ($0.005$) with $\omega_S = 16$, against $0.212\%$ ($0.008$) with the two-level $P$, and a pressure error of $22.7\%$ ($0.1$), against $13.4\%$ ($3.3$).
On Helmholtz, the inverse Laplacian reaches $0.582\%$ ($0.077$), comparable to $0.518\%$ ($0.086$) with the two-level $P$. On nonlinear diffusion, it reaches $2.25\%$ ($0.09$), against $0.826\%$ ($0.013$) with the two-level $P$.
On nonlinear diffusion and on Navier--Stokes, each of the three seeds of the two-level $P$ has a lower error than each seed of the fixed $P$ (Welch's $t$-test: $p = 0.001$ on nonlinear diffusion and in the velocity, $p = 0.04$ in the pressure). With three seeds and one design per PDE, these results show an advantage on these two benchmarks only, not over designed preconditioners in general.
The two-level $P$ is thus comparable to preconditioners designed for the PDE on Helmholtz and more accurate on nonlinear diffusion and Navier--Stokes, while it needs no such design, and its training uses no labels.

\subsubsection{Grid Refinement Study}\label{subsec:mesh}
A preconditioner for a discretized PDE should keep its quality when the grid is refined, although refinement makes the Jacobian larger and worse conditioned.
To examine whether the two-level preconditioner does, we study it \emph{offline}, i.e., without training a neural operator. Both levels are fitted at fixed states, frozen, and then tested as the preconditioner of a linear solver.

Specifically, we discretize Helmholtz and nonlinear diffusion on four grids, from $33^2$ to $257^2$ points, where $65^2$ is the grid of the benchmark. The benchmark's sampler gives the same continuous inputs on every grid, and its solver gives their reference solutions.
On each grid, the Jacobians are taken at the reference solutions of $64$ inputs, which take the place of the predictions of the network. The two levels are fitted as in \Cref{sec:method}: level~1 by recursive least squares on random probes, and level~2 by the regression \eqref{eq:gobj} on white synthetic errors. We use the pretraining settings of the main runs (\Cref{tab:hyper}) and $4000$ steps for level~2.
The reference solutions fix the states at which the Jacobians are taken; such labels are used for this diagnosis only.
We then measure the quality of the frozen preconditioner on held-out inputs by the number of iterations that GMRES \citep{saad2003iterative} needs on $QJx = Qb$ for $Q = I$, $\Pp$ and $P$ (\Cref{tab:mesh}). The closer $QJ$ is to the identity, the fewer iterations GMRES needs.
We also evaluate the band weights \eqref{eq:weight}.

Without $P$ and with level~1 alone, the number of iterations grows with the grid. With level~1 alone, it grows from $10$ to $43$--$60$ on Helmholtz and from $33$--$46$ to $138$--$147$ on nonlinear diffusion, as expected of a polynomial of fixed degree (\Cref{subsec:level1}).
For the two-level preconditioner, what matters is the coarsest grid of the U-Net.
The five-level U-Net of the main runs has a coarsest grid of $4\times4$ on the benchmark grid, where both levels need $3$--$4$ iterations on Helmholtz.
On the finer grids, however, the coarsest grid of the same U-Net grows to $8\times8$ and $16\times16$. GMRES then needs $7$ and $11$--$12$ iterations on Helmholtz.
In multigrid, levels are added under refinement, and the coarsest grid thus stays the same \citep{trottenberg2001multigrid}.
Likewise, adding one U-Net level per refinement keeps the coarsest grid at $4\times4$. Both levels then need $3$--$4$ iterations on Helmholtz on all four grids and $5$--$9$ on nonlinear diffusion.
Moreover, the spread of the band weights is at most $10^{0.07}$ and $10^{1.32}$, against $10^{6.1}$ to $10^{9.6}$ and $10^{4.3}$ to $10^{7.8}$ without $P$.
Consequently, the two-level preconditioner keeps its quality under refinement, provided the depth of the U-Net grows with the grid, as the number of levels does in multigrid.

On the larger space--time grids of Burgers and Allen--Cahn, adding U-Net levels until the coarsest grid is $4\times4$ leaves the number of GMRES iterations in the same range (\Cref{app:details}).

\begin{table}[t]
\centering\footnotesize
\caption{GMRES Iterations Under Grid Refinement}
\label{tab:mesh}
\setlength{\tabcolsep}{3.5pt}
\begin{tabular}{l r c c c c c c c c}
\toprule
& & \multicolumn{4}{c}{Helmholtz} & \multicolumn{4}{c}{Nonlinear diffusion} \\
\cmidrule(lr){3-6}\cmidrule(lr){7-10}
& & & & \multicolumn{2}{c}{two-level $P$} & & & \multicolumn{2}{c}{two-level $P$} \\
\cmidrule(lr){5-6}\cmidrule(lr){9-10}
Grid & $n$ & no $P$ & level 1 & 5 levels & coarsest $4^2$ & no $P$ & level 1 & 5 levels & coarsest $4^2$ \\
\midrule
$33^2$ & 961 & 88--98 & 10 & 3--4 & 3--4 & 115--142 & 33--46 & 6--8 & 5--7 \\
$65^2$ & 3{,}969 & 145--158 & 17--20 & 3--4 & 3--4 & 198--246 & 66--80 & 6--8 & 6--8 \\
$129^2$ & 16{,}129 & 130--203 & 32--33 & 7 & 3--4 & 282--322 & 118--126 & 7--8 & 5--7 \\
$257^2$ & 65{,}025 & 146--180 & 43--60 & 11--12 & 4 & 348--${>}400$ & 138--147 & 10--11 & 8--9 \\
\bottomrule
\end{tabular}
\notes{Iterations of GMRES on $QJx = Qb$ (left preconditioning, without restarts) until the relative norm of the preconditioned residual falls below $10^{-6}$. Minimum--maximum over three held-out inputs; ${>}400$: not converged in $400$ iterations. Both levels are fitted at the reference solutions of $64$ inputs, without training a neural operator (\Cref{subsec:mesh}). $n$: unknowns. Level~1: $m = 16$. The U-Net works on the unknowns padded to $32^2$, $64^2$, $128^2$ and $256^2$. 5 levels: the U-Net of the main runs on every grid (coarsest grid $2^2$, $4^2$, $8^2$, $16^2$). Coarsest $4^2$: $4$, $5$, $6$ and $7$ levels. On $65^2$, the grid of the benchmark, both are the U-Net of the main runs.}
\end{table}

\subsubsection{Computational Cost}\label{subsec:exp-cost}
\Cref{tab:cost} breaks one training step into phases.
With level~2, a step takes $262.0$\,ms on Helmholtz and $325.0$\,ms on nonlinear diffusion, against $169.3$ and $212.4$\,ms with level~1 alone. The largest item of level~2 is its learning ($76.7$ of $262.0$\,ms on Helmholtz), which never updates $\theta$ and can therefore run concurrently with training (\Cref{app:hyper}).
Moreover, the cost of the preconditioner does not grow with the network. A label-free method, in turn, needs no PDE solves.

\begin{table}[t]
\centering\footnotesize
\caption{Cost of One Training Step}
\label{tab:cost}
\setlength{\tabcolsep}{4pt}
\begin{tabular}{l ccc ccc}
\toprule
& \multicolumn{3}{c}{Helmholtz} & \multicolumn{3}{c}{Nonlinear diffusion} \\
\cmidrule(lr){2-4}\cmidrule(lr){5-7}
phase (median ms) & no $P$ & level 1 & levels 1 + 2 & no $P$ & level 1 & levels 1 + 2 \\
\midrule
network, residual, Adam on $\theta$ & 39.9 & 39.9 & 39.9 & 38.4 & 38.4 & 38.4 \\
backward pass & 49.2 & 71.5 & 69.1 & 47.2 & 75.1 & 83.4 \\
level 1: refit and application & -- & 57.8 & 57.8 & -- & 98.8 & 98.8 \\
level 2: application & -- & -- & 18.5 & -- & -- & 21.2 \\
level 2: synthetic errors and Adam step & -- & -- & 76.7 & -- & -- & 83.1 \\
\midrule
total & 89.2 & 169.3 & 262.0 & 85.6 & 212.4 & 325.0 \\
\bottomrule
\end{tabular}
\notes{Median over $30$ steps of the proposed method. Batch $32$, $m = 16$, $N = 128$ fixed training inputs, on an Apple M5 GPU.}
\end{table}

\section{Conclusion}\label{sec:conclusion}
We proposed an online automatic preconditioning method for the label-free training of neural operators.
A two-level preconditioner, a polynomial fitted in closed form (level~1) and a linear U-Net (level~2), is learned jointly with the neural operator and without labels, since one JVP turns any synthetic error into an exact residual--error pair.
On five benchmark PDEs, with the same architecture and settings for every PDE except one learning rate, the method substantially improves the accuracy of label-free training, and it is comparable to or more accurate than preconditioners designed for each PDE.
In most cases, label-free training is then more accurate than supervised training with $512$ labels.
In an offline study, the preconditioner is also grid-independent.

\bibliographystyle{abbrvnat}
\bibliography{ref}

\begin{thebibliography}{61}
\providecommand{\natexlab}[1]{#1}
\providecommand{\url}[1]{\texttt{#1}}
\expandafter\ifx\csname urlstyle\endcsname\relax
  \providecommand{\doi}[1]{doi: #1}\else
  \providecommand{\doi}{doi: \begingroup \urlstyle{rm}\Url}\fi

\bibitem[An et~al.(2026)An, Si, Ma, and Yan]{an2026lightweight}
K.~An, C.~Si, S.~Ma, and M.~Yan.
\newblock Lightweight geometric adaptation for training physics-informed neural
  networks.
\newblock \emph{arXiv preprint arXiv:2604.15392}, 2026.

\bibitem[Ashby et~al.(1992)Ashby, Manteuffel, and Otto]{ashby1992comparison}
S.~F. Ashby, T.~A. Manteuffel, and J.~S. Otto.
\newblock A comparison of adaptive {Chebyshev} and least squares polynomial
  preconditioning for {Hermitian} positive definite linear systems.
\newblock \emph{SIAM Journal on Scientific and Statistical Computing},
  13\penalty0 (1):\penalty0 1--29, 1992.
\newblock \doi{10.1137/0913001}.

\bibitem[Azulay and Treister(2023)]{azulay2023multigrid}
Y.~Azulay and E.~Treister.
\newblock Multigrid-augmented deep learning preconditioners for the {Helmholtz}
  equation.
\newblock \emph{SIAM Journal on Scientific Computing}, 45\penalty0
  (3):\penalty0 S127--S151, 2023.
\newblock \doi{10.1137/21M1433514}.

\bibitem[Bachmayr et~al.(2026)Bachmayr, Dahmen, Duan, and
  Oster]{bachmayr2026preconditioning}
M.~Bachmayr, W.~Dahmen, C.~Duan, and M.~Oster.
\newblock Preconditioning and numerical stability in neural network training
  for parametric {PDEs}.
\newblock \emph{arXiv preprint arXiv:2601.23185}, 2026.

\bibitem[Bayliss et~al.(1983)Bayliss, Goldstein, and
  Turkel]{bayliss1983iterative}
A.~Bayliss, C.~I. Goldstein, and E.~Turkel.
\newblock An iterative method for the {Helmholtz} equation.
\newblock \emph{Journal of Computational Physics}, 49\penalty0 (3):\penalty0
  443--457, 1983.
\newblock \doi{10.1016/0021-9991(83)90139-0}.

\bibitem[Benzi(2002)]{benzi2002preconditioning}
M.~Benzi.
\newblock Preconditioning techniques for large linear systems: A survey.
\newblock \emph{Journal of Computational Physics}, 182\penalty0 (2):\penalty0
  418--477, 2002.
\newblock \doi{10.1006/jcph.2002.7176}.

\bibitem[Chen et~al.(2026)Chen, Cui, Chen, Wang, and Ma]{chen2026training}
N.~Chen, C.~Cui, A.~Chen, S.~Wang, and R.~Ma.
\newblock On the training of physics-informed neural operators for solving
  parametric partial differential equations.
\newblock \emph{arXiv preprint arXiv:2606.06164}, 2026.

\bibitem[Concus and Golub(1973)]{concus1973use}
P.~Concus and G.~H. Golub.
\newblock Use of fast direct methods for the efficient numerical solution of
  nonseparable elliptic equations.
\newblock \emph{SIAM Journal on Numerical Analysis}, 10\penalty0 (6):\penalty0
  1103--1120, 1973.
\newblock \doi{10.1137/0710092}.

\bibitem[De~Ryck et~al.(2024)De~Ryck, Bonnet, Mishra, and
  de~B{\'e}zenac]{deryck2024operator}
T.~De~Ryck, F.~Bonnet, S.~Mishra, and E.~de~B{\'e}zenac.
\newblock An operator preconditioning perspective on training in
  physics-informed machine learning.
\newblock In \emph{International Conference on Learning Representations
  (ICLR)}, 2024.
\newblock URL \url{https://openreview.net/forum?id=WWlxFtR5sV}.

\bibitem[Dimola et~al.(2026)Dimola, Coclite, and Zunino]{dimola2026neural}
N.~Dimola, A.~Coclite, and P.~Zunino.
\newblock Neural preconditioning via {Krylov} subspace geometry.
\newblock \emph{Bollettino dell'Unione Matematica Italiana}, 19\penalty0
  (4):\penalty0 895--917, 2026.
\newblock \doi{10.1007/s40574-025-00522-2}.

\bibitem[Erlangga et~al.(2006)Erlangga, Oosterlee, and Vuik]{erlangga2006novel}
Y.~A. Erlangga, C.~W. Oosterlee, and C.~Vuik.
\newblock A novel multigrid based preconditioner for heterogeneous {Helmholtz}
  problems.
\newblock \emph{SIAM Journal on Scientific Computing}, 27\penalty0
  (4):\penalty0 1471--1492, 2006.
\newblock \doi{10.1137/040615195}.

\bibitem[Ernst and Gander(2012)]{ernst2012difficult}
O.~G. Ernst and M.~J. Gander.
\newblock Why it is difficult to solve {Helmholtz} problems with classical
  iterative methods.
\newblock In I.~G. Graham, T.~Y. Hou, O.~Lakkis, and R.~Scheichl, editors,
  \emph{Numerical Analysis of Multiscale Problems}, volume~83 of \emph{Lecture
  Notes in Computational Science and Engineering}, pages 325--363. Springer,
  2012.
\newblock \doi{10.1007/978-3-642-22061-6_10}.

\bibitem[Giraud et~al.(2026)Giraud, Kruse, Mycek, Shpakovych, and
  Xiang]{giraud2026neural}
L.~Giraud, C.~Kruse, P.~Mycek, M.~Shpakovych, and Y.~Xiang.
\newblock Neural network preconditioning: A case study for the solution of the
  parametric {Helmholtz} equation.
\newblock \emph{arXiv preprint arXiv:2610.16542}, 2026.

\bibitem[Greenfeld et~al.(2019)Greenfeld, Galun, Basri, Yavneh, and
  Kimmel]{greenfeld2019learning}
D.~Greenfeld, M.~Galun, R.~Basri, I.~Yavneh, and R.~Kimmel.
\newblock Learning to optimize multigrid {PDE} solvers.
\newblock In \emph{International Conference on Machine Learning (ICML)},
  volume~97 of \emph{Proceedings of Machine Learning Research}, pages
  2415--2423. PMLR, 2019.
\newblock URL \url{https://proceedings.mlr.press/v97/greenfeld19a.html}.

\bibitem[Griese et~al.(2025)Griese, Hoppe, R{\"u}ttgers, and
  Knechtges]{griese2025preconditioned}
F.~Griese, F.~Hoppe, A.~R{\"u}ttgers, and P.~Knechtges.
\newblock Preconditioned {FEM}-based neural networks for solving incompressible
  fluid flows and related inverse problems.
\newblock \emph{Journal of Computational and Applied Mathematics},
  469:\penalty0 116663, 2025.
\newblock \doi{10.1016/j.cam.2025.116663}.

\bibitem[Hasani and Ward(2025)]{hasani2025generating}
E.~Hasani and R.~A. Ward.
\newblock Generating synthetic data for neural operators.
\newblock \emph{The SMAI Journal of Computational Mathematics}, 11:\penalty0
  497--516, 2025.
\newblock \doi{10.5802/smai-jcm.132}.

\bibitem[H{\"a}usner et~al.(2024)H{\"a}usner, {\"O}ktem, and
  Sj{\"o}lund]{hausner2024neural}
P.~H{\"a}usner, O.~{\"O}ktem, and J.~Sj{\"o}lund.
\newblock Neural incomplete factorization: learning preconditioners for the
  conjugate gradient method.
\newblock \emph{Transactions on Machine Learning Research}, 2024.
\newblock ISSN 2835-8856.
\newblock URL \url{https://openreview.net/forum?id=FozLrZ3CI5}.

\bibitem[He and Xu(2019)]{he2019mgnet}
J.~He and J.~Xu.
\newblock {MgNet}: A unified framework of multigrid and convolutional neural
  network.
\newblock \emph{Science China Mathematics}, 62\penalty0 (7):\penalty0
  1331--1354, 2019.
\newblock \doi{10.1007/s11425-019-9547-2}.

\bibitem[He et~al.(2026)He, Liang, Zhao, and Zhong]{he2026frequency}
R.~Y. He, Y.~Liang, H.~Zhao, and Y.~Zhong.
\newblock From frequency bias to spectral balance: Operator-aware
  preconditioners for {PINNs}.
\newblock \emph{arXiv preprint arXiv:2603.00904}, 2026.

\bibitem[Hutchinson(1990)]{hutchinson1990stochastic}
M.~F. Hutchinson.
\newblock A stochastic estimator of the trace of the influence matrix for
  {Laplacian} smoothing splines.
\newblock \emph{Communications in Statistics -- Simulation and Computation},
  19\penalty0 (2):\penalty0 433--450, 1990.
\newblock \doi{10.1080/03610919008812866}.

\bibitem[Jnini and Vella(2025)]{jnini2025dual}
A.~Jnini and F.~Vella.
\newblock Dual natural gradient descent for scalable training of
  physics-informed neural networks.
\newblock \emph{Transactions on Machine Learning Research}, 2025.
\newblock ISSN 2835-8856.
\newblock URL \url{https://openreview.net/forum?id=GDHVRy6SDd}.

\bibitem[Jnini et~al.(2024)Jnini, Vella, and Zeinhofer]{jnini2024gauss}
A.~Jnini, F.~Vella, and M.~Zeinhofer.
\newblock {Gauss--Newton} natural gradient descent for physics-informed
  computational fluid dynamics.
\newblock \emph{arXiv preprint arXiv:2402.10680}, 2024.

\bibitem[Johnson et~al.(1983)Johnson, Micchelli, and
  Paul]{johnson1983polynomial}
O.~G. Johnson, C.~A. Micchelli, and G.~Paul.
\newblock Polynomial preconditioners for conjugate gradient calculations.
\newblock \emph{SIAM Journal on Numerical Analysis}, 20\penalty0 (2):\penalty0
  362--376, 1983.
\newblock \doi{10.1137/0720025}.

\bibitem[Kingma and Ba(2015)]{kingma2015adam}
D.~P. Kingma and J.~Ba.
\newblock Adam: A method for stochastic optimization.
\newblock In \emph{International Conference on Learning Representations
  (ICLR)}, 2015.

\bibitem[Kopani{\v{c}}{\'a}kov{\'a} and
  Karniadakis(2025)]{kopanicakova2025deeponet}
A.~Kopani{\v{c}}{\'a}kov{\'a} and G.~E. Karniadakis.
\newblock {DeepONet} based preconditioning strategies for solving parametric
  linear systems of equations.
\newblock \emph{SIAM Journal on Scientific Computing}, 47\penalty0
  (1):\penalty0 C151--C181, 2025.
\newblock \doi{10.1137/24M162861X}.

\bibitem[Kovachki et~al.(2023)Kovachki, Li, Liu, Azizzadenesheli, Bhattacharya,
  Stuart, and Anandkumar]{kovachki2023neural}
N.~Kovachki, Z.~Li, B.~Liu, K.~Azizzadenesheli, K.~Bhattacharya, A.~Stuart, and
  A.~Anandkumar.
\newblock Neural operator: Learning maps between function spaces with
  applications to {PDEs}.
\newblock \emph{Journal of Machine Learning Research}, 24\penalty0
  (89):\penalty0 1--97, 2023.
\newblock URL \url{http://jmlr.org/papers/v24/21-1524.html}.

\bibitem[Krishnapriyan et~al.(2021)Krishnapriyan, Gholami, Zhe, Kirby, and
  Mahoney]{krishnapriyan2021characterizing}
A.~S. Krishnapriyan, A.~Gholami, S.~Zhe, R.~M. Kirby, and M.~W. Mahoney.
\newblock Characterizing possible failure modes in physics-informed neural
  networks.
\newblock In \emph{Advances in Neural Information Processing Systems},
  volume~34, pages 26548--26560, 2021.
\newblock URL
  \url{https://proceedings.neurips.cc/paper_files/paper/2021/hash/df438e5206f31600e6ae4af72f2725f1-Abstract.html}.

\bibitem[Le~Boudec et~al.(2025)Le~Boudec, de~B{\'e}zenac, Serrano,
  Regueiro-Espino, Yin, and Gallinari]{leboudec2025learning}
L.~Le~Boudec, E.~de~B{\'e}zenac, L.~Serrano, R.~D. Regueiro-Espino, Y.~Yin, and
  P.~Gallinari.
\newblock Learning a neural solver for parametric {PDEs} to enhance
  physics-informed methods.
\newblock In \emph{International Conference on Learning Representations
  (ICLR)}, 2025.

\bibitem[Lee et~al.(2026)Lee, Kopani{\v{c}}{\'a}kov{\'a}, and
  Karniadakis]{lee2024twolevel}
Y.~Lee, A.~Kopani{\v{c}}{\'a}kov{\'a}, and G.~E. Karniadakis.
\newblock Two-level overlapping additive {Schwarz} preconditioner for training
  scientific machine learning applications.
\newblock \emph{Computer Methods in Applied Mechanics and Engineering},
  448:\penalty0 118400, 2026.
\newblock \doi{10.1016/j.cma.2025.118400}.

\bibitem[Li et~al.(2023)Li, Chen, Du, and Matusik]{li2023learning}
Y.~Li, P.~Y. Chen, T.~Du, and W.~Matusik.
\newblock Learning preconditioners for conjugate gradient {PDE} solvers.
\newblock In \emph{International Conference on Machine Learning (ICML)}, volume
  202 of \emph{Proceedings of Machine Learning Research}, pages 19425--19439.
  PMLR, 2023.
\newblock URL \url{https://proceedings.mlr.press/v202/li23e.html}.

\bibitem[Li et~al.(2021)Li, Kovachki, Azizzadenesheli, Liu, Bhattacharya,
  Stuart, and Anandkumar]{li2021fourier}
Z.~Li, N.~Kovachki, K.~Azizzadenesheli, B.~Liu, K.~Bhattacharya, A.~Stuart, and
  A.~Anandkumar.
\newblock Fourier neural operator for parametric partial differential
  equations.
\newblock In \emph{International Conference on Learning Representations
  (ICLR)}, 2021.

\bibitem[Li et~al.(2024)Li, Zheng, Kovachki, Jin, Chen, Liu, Azizzadenesheli,
  and Anandkumar]{li2024physics}
Z.~Li, H.~Zheng, N.~Kovachki, D.~Jin, H.~Chen, B.~Liu, K.~Azizzadenesheli, and
  A.~Anandkumar.
\newblock Physics-informed neural operator for learning partial differential
  equations.
\newblock \emph{ACM/IMS Journal of Data Science}, 1\penalty0 (3):\penalty0
  1--27, 2024.
\newblock \doi{10.1145/3648506}.

\bibitem[Liu et~al.(2025)Liu, Budd, and Sch{\"o}nlieb]{liu2025inverse}
C.~Liu, C.~Budd, and C.-B. Sch{\"o}nlieb.
\newblock Inverse evolution data augmentation for neural {PDE} solvers.
\newblock \emph{Philosophical Transactions of the Royal Society A:
  Mathematical, Physical and Engineering Sciences}, 383\penalty0
  (2298):\penalty0 20240242, 2025.
\newblock \doi{10.1098/rsta.2024.0242}.

\bibitem[Liu and Nocedal(1989)]{liu1989limited}
D.~C. Liu and J.~Nocedal.
\newblock On the limited memory {BFGS} method for large scale optimization.
\newblock \emph{Mathematical Programming}, 45\penalty0 (1--3):\penalty0
  503--528, 1989.
\newblock \doi{10.1007/BF01589116}.

\bibitem[Liu et~al.(2026)Liu, Wang, Baptista, Stuart, and
  Anandkumar]{liu2026wasp}
R.~Liu, C.~Wang, R.~Baptista, A.~Stuart, and A.~Anandkumar.
\newblock {WaSP}: {Wasserstein} data synthesis pipeline for solver-free
  operator learning.
\newblock \emph{arXiv preprint arXiv:2611.07646}, 2026.

\bibitem[Liu et~al.(2024)Liu, Su, Yao, Hao, Su, Wu, and
  Zhu]{liu2024preconditioning}
S.~Liu, C.~Su, J.~Yao, Z.~Hao, H.~Su, Y.~Wu, and J.~Zhu.
\newblock Preconditioning for physics-informed neural networks.
\newblock \emph{arXiv preprint arXiv:2402.00531}, 2024.

\bibitem[Lu et~al.(2021)Lu, Jin, Pang, Zhang, and Karniadakis]{lu2021learning}
L.~Lu, P.~Jin, G.~Pang, Z.~Zhang, and G.~E. Karniadakis.
\newblock Learning nonlinear operators via {DeepONet} based on the universal
  approximation theorem of operators.
\newblock \emph{Nature Machine Intelligence}, 3\penalty0 (3):\penalty0
  218--229, 2021.
\newblock \doi{10.1038/s42256-021-00302-5}.

\bibitem[Majumdar et~al.(2023)Majumdar, Varhade, Karande, and
  Vig]{majumdar2023can}
R.~Majumdar, A.~Varhade, S.~Karande, and L.~Vig.
\newblock Can physics informed neural operators self improve?
\newblock In \emph{NeurIPS Workshop on the Symbiosis of Deep Learning and
  Differential Equations}, 2023.

\bibitem[Mardal and Winther(2011)]{mardal2011preconditioning}
K.-A. Mardal and R.~Winther.
\newblock Preconditioning discretizations of systems of partial differential
  equations.
\newblock \emph{Numerical Linear Algebra with Applications}, 18\penalty0
  (1):\penalty0 1--40, 2011.
\newblock \doi{10.1002/nla.716}.

\bibitem[M{\"u}ller and Zeinhofer(2023)]{muller2023achieving}
J.~M{\"u}ller and M.~Zeinhofer.
\newblock Achieving high accuracy with {PINNs} via energy natural gradient
  descent.
\newblock In \emph{International Conference on Machine Learning (ICML)}, volume
  202 of \emph{Proceedings of Machine Learning Research}, pages 25471--25485.
  PMLR, 2023.
\newblock URL \url{https://proceedings.mlr.press/v202/muller23b.html}.

\bibitem[Nicolaides(1987)]{nicolaides1987deflation}
R.~A. Nicolaides.
\newblock Deflation of conjugate gradients with applications to boundary value
  problems.
\newblock \emph{SIAM Journal on Numerical Analysis}, 24\penalty0 (2):\penalty0
  355--365, 1987.
\newblock \doi{10.1137/0724027}.

\bibitem[O'Leary-Roseberry et~al.(2024)O'Leary-Roseberry, Chen, Villa, and
  Ghattas]{olearyroseberry2024derivative}
T.~O'Leary-Roseberry, P.~Chen, U.~Villa, and O.~Ghattas.
\newblock Derivative-informed neural operator: An efficient framework for
  high-dimensional parametric derivative learning.
\newblock \emph{Journal of Computational Physics}, 496:\penalty0 112555, 2024.
\newblock \doi{10.1016/j.jcp.2023.112555}.

\bibitem[Raissi et~al.(2019)Raissi, Perdikaris, and
  Karniadakis]{raissi2019physics}
M.~Raissi, P.~Perdikaris, and G.~E. Karniadakis.
\newblock Physics-informed neural networks: A deep learning framework for
  solving forward and inverse problems involving nonlinear partial differential
  equations.
\newblock \emph{Journal of Computational Physics}, 378:\penalty0 686--707,
  2019.
\newblock \doi{10.1016/j.jcp.2018.10.045}.

\bibitem[Rathore et~al.(2024)Rathore, Lei, Frangella, Lu, and
  Udell]{rathore2024challenges}
P.~Rathore, W.~Lei, Z.~Frangella, L.~Lu, and M.~Udell.
\newblock Challenges in training {PINNs}: A loss landscape perspective.
\newblock In \emph{International Conference on Machine Learning (ICML)}, volume
  235 of \emph{Proceedings of Machine Learning Research}, pages 42159--42191.
  PMLR, 2024.
\newblock URL \url{https://proceedings.mlr.press/v235/rathore24a.html}.

\bibitem[Ronneberger et~al.(2015)Ronneberger, Fischer, and
  Brox]{ronneberger2015unet}
O.~Ronneberger, P.~Fischer, and T.~Brox.
\newblock {U-Net}: Convolutional networks for biomedical image segmentation.
\newblock In N.~Navab, J.~Hornegger, W.~M. Wells, and A.~F. Frangi, editors,
  \emph{Medical Image Computing and Computer-Assisted Intervention -- {MICCAI}
  2015}, volume 9351 of \emph{Lecture Notes in Computer Science}, pages
  234--241. Springer International Publishing, 2015.
\newblock \doi{10.1007/978-3-319-24574-4_28}.

\bibitem[Saad(1985)]{saad1985practical}
Y.~Saad.
\newblock Practical use of polynomial preconditionings for the conjugate
  gradient method.
\newblock \emph{SIAM Journal on Scientific and Statistical Computing},
  6\penalty0 (4):\penalty0 865--881, 1985.
\newblock \doi{10.1137/0906059}.

\bibitem[Saad(2003)]{saad2003iterative}
Y.~Saad.
\newblock \emph{Iterative Methods for Sparse Linear Systems}.
\newblock SIAM, Philadelphia, 2nd edition, 2003.
\newblock \doi{10.1137/1.9780898718003}.

\bibitem[Schwencke and Furtlehner(2025)]{schwencke2025anagram}
N.~Schwencke and C.~Furtlehner.
\newblock {ANaGRAM}: A natural gradient relative to adapted model for efficient
  {PINNs} learning.
\newblock In \emph{International Conference on Learning Representations
  (ICLR)}, 2025.
\newblock URL \url{https://openreview.net/forum?id=o1IiiNIoaA}.

\bibitem[Sojitra and San(2025)]{sojitra2025method}
A.~Sojitra and O.~San.
\newblock Method of manufactured learning for solver-free training of neural
  operators.
\newblock \emph{arXiv preprint arXiv:2511.12890}, 2025.

\bibitem[Song et~al.(2025)Song, Cao, and Zhang]{song2025matrix}
J.~Song, W.~Cao, and W.~Zhang.
\newblock A matrix preconditioning framework for physics-informed neural
  networks based on the adjoint method.
\newblock \emph{Physics of Fluids}, 37\penalty0 (9):\penalty0 093614, 2025.
\newblock \doi{10.1063/5.0285013}.

\bibitem[Tang et~al.(2009)Tang, Nabben, Vuik, and Erlangga]{tang2009comparison}
J.~M. Tang, R.~Nabben, C.~Vuik, and Y.~A. Erlangga.
\newblock Comparison of two-level preconditioners derived from deflation,
  domain decomposition and multigrid methods.
\newblock \emph{Journal of Scientific Computing}, 39\penalty0 (3):\penalty0
  340--370, 2009.
\newblock \doi{10.1007/s10915-009-9272-6}.

\bibitem[Trottenberg et~al.(2001)Trottenberg, Oosterlee, and
  Sch{\"u}ller]{trottenberg2001multigrid}
U.~Trottenberg, C.~W. Oosterlee, and A.~Sch{\"u}ller.
\newblock \emph{Multigrid}.
\newblock Academic Press, San Diego, 2001.

\bibitem[Wang et~al.(2021{\natexlab{a}})Wang, Teng, and
  Perdikaris]{wang2021understanding}
S.~Wang, Y.~Teng, and P.~Perdikaris.
\newblock Understanding and mitigating gradient flow pathologies in
  physics-informed neural networks.
\newblock \emph{SIAM Journal on Scientific Computing}, 43\penalty0
  (5):\penalty0 A3055--A3081, 2021{\natexlab{a}}.
\newblock \doi{10.1137/20M1318043}.

\bibitem[Wang et~al.(2021{\natexlab{b}})Wang, Wang, and
  Perdikaris]{wang2021learning}
S.~Wang, H.~Wang, and P.~Perdikaris.
\newblock Learning the solution operator of parametric partial differential
  equations with physics-informed {DeepONets}.
\newblock \emph{Science Advances}, 7\penalty0 (40):\penalty0 eabi8605,
  2021{\natexlab{b}}.
\newblock \doi{10.1126/sciadv.abi8605}.

\bibitem[Wang et~al.(2022)Wang, Yu, and Perdikaris]{wang2022when}
S.~Wang, X.~Yu, and P.~Perdikaris.
\newblock When and why {PINNs} fail to train: A neural tangent kernel
  perspective.
\newblock \emph{Journal of Computational Physics}, 449:\penalty0 110768, 2022.
\newblock \doi{10.1016/j.jcp.2021.110768}.

\bibitem[Wang et~al.(2025)Wang, Bhartari, Li, and Perdikaris]{wang2025gradient}
S.~Wang, A.~K. Bhartari, B.~Li, and P.~Perdikaris.
\newblock Gradient alignment in physics-informed neural networks: A
  second-order optimization perspective.
\newblock In \emph{Advances in Neural Information Processing Systems}, 2025.
\newblock URL \url{https://openreview.net/forum?id=iweeVl1RHU}.

\bibitem[Wen et~al.(2026)Wen, Mishra, and Zeinhofer]{wen2026preconditioned}
S.~Wen, S.~Mishra, and M.~Zeinhofer.
\newblock Preconditioned physics-informed neural operator training.
\newblock \emph{arXiv preprint arXiv:2609.36216}, 2026.

\bibitem[Xu and Zikatanov(2017)]{xu2017algebraic}
J.~Xu and L.~Zikatanov.
\newblock Algebraic multigrid methods.
\newblock \emph{Acta Numerica}, 26:\penalty0 591--721, 2017.
\newblock \doi{10.1017/S0962492917000083}.

\bibitem[Yang et~al.(2026)Yang, Lu, and Mou]{yang2026derivative}
X.~Yang, L.~Lu, and S.~Mou.
\newblock Derivative-informed training of neural operators on-the-fly via
  sketched tangent consistency.
\newblock In \emph{Advances in Neural Information Processing Systems}, 2026.
\newblock URL \url{https://openreview.net/forum?id=RO1LZT9pc2}.

\bibitem[You et~al.(2025)You, Zhou, Fan, and Meng]{you2025physics}
W.~You, S.~Zhou, D.~Fan, and X.~Meng.
\newblock Physics-informed sampler for solver-free data generation in operator
  learning.
\newblock \emph{arXiv preprint arXiv:2509.00867}, 2025.

\bibitem[Zhang et~al.(2024)Zhang, Kahana, Kopani{\v{c}}{\'a}kov{\'a}, Turkel,
  Ranade, Pathak, and Karniadakis]{zhang2024blending}
E.~Zhang, A.~Kahana, A.~Kopani{\v{c}}{\'a}kov{\'a}, E.~Turkel, R.~Ranade,
  J.~Pathak, and G.~E. Karniadakis.
\newblock Blending neural operators and relaxation methods in {PDE} numerical
  solvers.
\newblock \emph{Nature Machine Intelligence}, 6\penalty0 (11):\penalty0
  1303--1313, 2024.
\newblock \doi{10.1038/s42256-024-00910-x}.

\end{thebibliography}

\begin{appendices}
\crefalias{section}{appendix}

\section{Related Work}\label{sec:review}

\subsection{Physics-Informed Training of Neural Operators}\label{subsec:review-no}
Physics-informed losses train neural operators, such as the Fourier neural operator \citep{li2021fourier} and DeepONet \citep{lu2021learning}, alongside or instead of labels \citep{wang2021learning,li2024physics}.
Derivative-informed training additionally supervises the Jacobian of the operator \citep{olearyroseberry2024derivative,yang2026derivative}, whose benchmarks we use.
For PINNs, training on residuals suffers from imbalanced gradients \citep{wang2021understanding}, spectral bias \citep{wang2022when}, failure on convection- and reaction-dominated problems \citep{krishnapriyan2021characterizing} and an ill-conditioned loss landscape \citep{rathore2024challenges}. \citet{deryck2024operator} trace the latter to the conditioning of the differential operator.
For neural operators, a carefully designed physics-informed pipeline can match data-driven training \citep{chen2026training}, and self-training on pseudo-labels brings physics-only training close to it \citep{majumdar2023can}. Solver-free data generation, in turn, manufactures labels from solutions chosen first \citep{hasani2025generating,sojitra2025method,you2025physics,liu2026wasp}, or for time-dependent problems steps a chosen state backward in time \citep{liu2025inverse}.

\subsection{Optimizer-Side Remedies}\label{subsec:review-opt}
A first line of work preconditions the parameter update. Examples are quasi-Newton and Newton--CG steps \citep{rathore2024challenges}, energy natural gradients and Gauss--Newton methods \citep{muller2023achieving,jnini2024gauss,jnini2025dual,schwencke2025anagram}, gradient alignment \citep{wang2025gradient}, domain decomposition in parameter space \citep{lee2024twolevel}, secant-based corrections \citep{an2026lightweight} and learned update rules \citep{leboudec2025learning}.
These methods change how fast the loss decreases, but not what it measures. We change the loss and leave the optimizer unchanged, so the two approaches are complementary.

\subsection{Preconditioned Residuals and Learned Preconditioners}\label{subsec:review-problem}
Classical preconditioners for discretized PDEs include incomplete factorizations, polynomial, multigrid and domain decomposition methods \citep{saad2003iterative,benzi2002preconditioning,trottenberg2001multigrid}. Polynomial preconditioners are fitted to a spectral interval \citep{johnson1983polynomial,saad1985practical,ashby1992comparison}, two-level preconditioners add a coarse or deflation correction \citep{nicolaides1987deflation,tang2009comparison,xu2017algebraic}, and the indefinite Helmholtz equation has dedicated designs \citep{erlangga2006novel,ernst2012difficult}.

Preconditioned residuals have been used to train single PINN instances, with incomplete LU factors \citep{liu2024preconditioning,song2025matrix}, the Green's function of a reference operator \citep{he2026frequency} or a preconditioned parametrization \citep{deryck2024operator}. For parametric problems, they use fixed Cholesky factors of the Stokes blocks \citep{griese2025preconditioned} or multilevel frames for operators equivalent to a fixed reference \citep{bachmayr2026preconditioning}.
Closest to our setting, \citet{wen2026preconditioned} train physics-informed neural operators with a multigrid V-cycle built once for a fixed finite-element operator. They report label-free errors of $5.1\%$, $3.2\%$ and $1.6\%$ on Poisson, Allen--Cahn and Stokes, against $4.7\%$, $2.0\%$ and $3.3\%$ with labels. The fixed-$P$ baseline of \Cref{subsec:setup} is of this type.
\citet{yang2026derivative} meet the same conditioning in derivative-informed training and design an operator-aware conditioning for each class of operators.

Learned preconditioners and solvers are trained offline, for Krylov methods \citep{li2023learning,hausner2024neural,kopanicakova2025deeponet}, multigrid components \citep{greenfeld2019learning} or hybrid solvers \citep{zhang2024blending}, and multigrid has been written as a convolutional network \citep{he2019mgnet}.
Closest to our level~2, \citet{azulay2023multigrid} use a U-Net as the coarse-grid solver of a shifted-Laplacian preconditioner for Helmholtz problems. \citet{giraud2026neural} and \citet{dimola2026neural} train U-Net preconditioners without reference solutions, inside FGMRES and on random unit vectors, respectively.

\section{Proof for Level 1}\label{app:proofs}
\begin{proposition}\label{prop:rls}
(i) $c_k$ in \eqref{eq:rls} is the unique minimizer of the objective in \eqref{eq:rls-obj} whenever $H_k + \varrho_kI \succ 0$. (ii) Assume a fixed $J$, $s = 1$, $\gamma = 1$, $\varrho_k \equiv \varrho$ and independent standard Gaussian probes. Let $\Phi_j = JT_j(X)$ and $M_{ij} = \tr(\Phi_i^\top\Phi_j)$, with $M \succ 0$. Then $c_k \to c^\ast$ almost surely, the unique minimizer of $\norm{I - Jp_c(J)}_F^2$.
\end{proposition}
\begin{proof}
(i) The objective is $c^\top(H_k + \varrho_kI)c - 2b_k^\top c + \mathrm{const}$ with $H_k, b_k$ as in \eqref{eq:rls}. It is strictly convex with minimizer $(H_k + \varrho_kI)^{-1}b_k$. (ii) $\bE[V^\top V]_{ij} = \tr(\Phi_i^\top\Phi_j) = M_{ij}$ and $\bE[V^\top z]_i = \tr(\Phi_i) \eqqcolon h_i$. By the strong law of large numbers, $H_k/k \to M$ and $b_k/k \to h$ almost surely, so $c_k = (H_k/k + (\varrho/k)I)^{-1}(b_k/k) \to M^{-1}h$. Finally, $\norm{I - \sum_j c_j\Phi_j}_F^2 = n - 2h^\top c + c^\top Mc$ has the unique minimizer $M^{-1}h$.
\end{proof}

\section{Benchmark Details}\label{app:details}
\textbf{PDEs} \citep{yang2026derivative}. Helmholtz: $(-\Delta_h - \omega^2e^{2a})u = f$, $\omega = 5$, $65^2$ grid, zero Dirichlet data. The log-coefficient $a$ comes from a cosine expansion with spectral decay $(12.5 + 0.5\pi^2(k^2 + l^2))^{-1}$. Inputs with a response norm above three times the median are rejected. Nonlinear diffusion: $-\nabla\cdot(e^a\nabla u) + u^3 = f$ on $65^2$, $a$ from the $800$ largest modes of a cosine Karhunen--Lo\`eve expansion of $(\frac{10}{3}I - \frac1{30}\Delta)^{-2}$, four Gaussian sources. Burgers 1D: $u_t + uu_x = \nu u_{xx} + f(t)$, $\nu = 0.01$, zero boundary and initial values, $T = 1$. Here $f$ is a sum of $16$ Gaussian bumps in time with $\mathcal N(0, 1.5^2)$ amplitudes. The residual is the generator's implicit scheme on $128$ interior nodes and $200$ steps, and the FNO grid is $64\times100$. Allen--Cahn 1D: $u_t = \eps^2u_{xx} + u - u^3$, $\eps = 0.03$, periodic, $T = 5$. The initial phase fields come from a Mat\'ern field mapped through $\tanh$. The residual is a Crank--Nicolson step between the $40$ stored frames with the spectral Laplacian. The network has the hard initial-condition ansatz of the benchmark. Steady Navier--Stokes: $-\mu\Delta\mathbf u + (\mathbf u\cdot\nabla)\mathbf u + \nabla p = \mathbf f$, $\nabla\cdot\mathbf u - \alpha h^2\Delta p = 0$, $\mu = 0.1$, $\alpha = 10^{-3}$, $64^2$ grid. The forcings are solenoidal, with amplitude in $[16, 24]$. The reported error is that of the velocity; \Cref{tab:main} also reports that of the pressure. Fresh inputs are drawn with the benchmarks' own samplers, from seeds disjoint from those of the training, validation and test sets. For Helmholtz, they are drawn from a pool of $16{,}384$ inputs with the benchmark's rejection. The runs with fixed inputs in \Cref{fig:twolevel}(c) and \Cref{tab:cost} use $N = 128$ training inputs of the benchmarks.

\begin{figure}[t]
\centering
\caption{Band Weights and Nonlinear Diffusion}
\label{fig:nld}
\includegraphics[width=\linewidth]{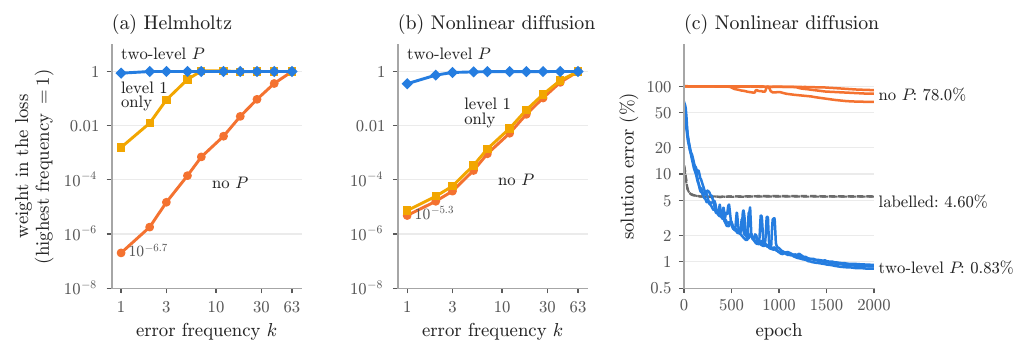}
\notes{(a), (b) The weight $\mu_b$ that the loss gives to an error of frequency $k$ \eqref{eq:weight}, relative to the highest frequency. The weights are taken at the end of label-free training with the two-level $P$ (seed~0; no labels). (c) Validation error on nonlinear diffusion during training, three seeds per method, running medians over $41$ epochs. Labels: mean test error (\Cref{tab:main}).}
\end{figure}

\textbf{Band weights of \Cref{fig:nld}(a), (b) and landscapes of \Cref{fig:twolevel}(a), (b).} On an $h\times w$ grid, let $s_{kl}$ denote the discrete sine vector of mode $(k,l)$, whose frequency is $q_{kl} = \max(h,w)\max(k/h,\, l/w)$. Ten bands $\Omega_b = \{(k,l) : t_{b-1} < q_{kl} \le t_b\}$, with $t_0 = 0$ and $t_b = \max(h,w)^{b/10}$, divide the modes geometrically, and bands without modes are dropped. A band-limited white error of band $b$ is $z = \sum_{(k,l)\in\Omega_b}\xi_{kl}s_{kl}$ with independent $\xi_{kl} \sim \mathcal N(0,1)$. The band weights are computed at the final checkpoint of the free-input two-level run (seed~0). We use $8$ fresh inputs and $8$ band-limited white errors per band (ten geometric bands). We take the median of $\norm{QJz}^2/\norm{z}^2$ for $Q = I$, $\Pp$ and $P$. The level-1 coefficients and the level-2 network are those saved in that checkpoint, with nothing refitted or trained. The error shares quoted in \Cref{subsec:mechanism} split the actual error on $32$ validation inputs into the same bands (labels used for this diagnosis only). The landscapes of \Cref{fig:twolevel}(a) and (b) are computed directly. At every grid point, the residual is evaluated at the perturbed reference solutions. The preconditioner saved in the final checkpoint (level-1 coefficients and level-2 network) is then applied, with nothing refitted or trained. $z_{\mathrm{high}}$ is a band-limited white error of the highest band (fixed seed). The gradient steps start at $(0.85, 0.85)$ and differentiate the same computed loss. Each surface is quadratic, since the residual is affine in $u$ and $P$ is held fixed.

\textbf{U-Net depth on Burgers and Allen--Cahn.} On the space--time grids of Burgers ($256^2$ after padding) and Allen--Cahn ($128^2$), the five-level U-Net of the main runs has a coarsest grid of $16\times16$ and $8\times8$. We therefore compared it offline with seven and six levels, whose coarsest grid is $4\times4$. On Burgers, the added levels raise the weights of the two lowest bands from $0.30$ and $0.56$ to $1.03$ and $1.04$. The number of GMRES iterations, however, stays in the same range: $16$--$38$ with five levels and $14$--$45$ with seven, against $81$--$91$ with level~1 alone. On Allen--Cahn, GMRES needs $8$--$12$ iterations with five levels and $9$--$12$ with six, against $40$--$41$ with level~1 alone.

\section{Implementation Details and Settings}\label{app:hyper}
\textbf{Level~1.}
The polynomial has $m = 16$ terms, i.e., degree $15$. At every step, $s = 4$ probes are drawn, each paired with a sample drawn at random from the minibatch.
The forgetting factor is $\gamma = 0.99$, i.e., the fit averages over about $1/(1-\gamma) = 100$ steps. The ridge coefficient is relative, $\varrho_k = 10^{-6}\tr(H_k)/m$. Its strength is thus independent of the scale of $J$, which differs by orders of magnitude between PDEs.
Before training, the coefficients are fitted by $100$ refits at the initial predictions of $512$ inputs.
In terms of cost, a refit takes $sm$ JVPs, whereas the application of level~1 takes $m-1$ JVPs per sample and the backward pass as many vector--Jacobian products.
The bound $\beta$ is $1.1$ times a $30$-step power-iteration estimate of the largest eigenvalue of $J$ at the first step.
If the spectrum of $J$ lies in $[0,\beta]$, that of $X$ lies in $[-1,1]$, and the recurrence of \Cref{lem:recurrence} does not grow (exactly so for a symmetric $J$). A growth $\max_j\norm{Y_j}/\norm{Y_0} > 1.5$ therefore signals a Jacobian that reaches beyond the bound.
In that case, $\beta$ is raised to at least twice its value, and the statistics $H_k$ and $b_k$ of \eqref{eq:rls} are reset, since they are expressed in the basis that $\beta$ defines.

\textbf{Level~2.}
The application of level~2 adds one JVP and one U-Net pass per sample. Its learning adds, on average per step, a few synthetic errors of $m+1$ JVPs each and one Adam step of the U-Net. Neither cost grows with the size of the neural operator (\Cref{subsec:exp-cost}).
Moreover, this learning needs only the current states and JVPs of the residual at them, and it never updates $\theta$. It can therefore run concurrently with the training of the network, for example on a second device, with $\Pn$ refreshed asynchronously.
\textbf{Online learning rate of level~2.}
The online learning rate of level~2 is the only setting that differs between PDEs. It is chosen per PDE from $\{10^{-5}, 10^{-4}\}$, with three seeds for each value, as the value whose final models have the lower mean validation error (on Navier--Stokes, of the velocity). The choice uses the labelled validation set of the benchmark, as does the checkpoint selection of the labelled method, whereas training itself uses no labels. Test errors never enter the choice.
It gives $10^{-5}$ on Helmholtz, Burgers and Allen--Cahn and $10^{-4}$ on nonlinear diffusion and Navier--Stokes. The method is otherwise the same.
\Cref{tab:glr} reports both values. The test error does not differ significantly between them on any PDE (Welch's $t$-test, $p \ge 0.14$), and on Navier--Stokes, the pressure error varies strongly across seeds with both.

Finally, an epoch that ends with a non-finite loss is undone, i.e., training resumes from the last checkpoint with half the learning rate and a new random stream (at most five times).
All settings are listed in \Cref{tab:hyper}.

\begin{table}[h]
\centering\footnotesize
\caption{Settings of the Two Levels}
\label{tab:hyper}
\setlength{\tabcolsep}{5pt}
\begin{tabular}{l p{0.68\linewidth}}
\toprule
\multicolumn{2}{l}{\textbf{Level 1: polynomial}} \\
terms $m$ (degree $m-1$) & $16$ \\
probes per step $s$ & $4$, each on the Jacobian of a random sample of the minibatch \\
forgetting factor $\gamma$; ridge $\varrho_k$ & $0.99$; $10^{-6}\tr(H_k)/m$ \\
spectral bound $\beta$ & $1.1\times$ a $30$-step power estimate; raised when the recurrence grows by more than $1.5$ \\
initial fit & $100$ refits at the initial predictions of $512$ inputs \\
\midrule
\multicolumn{2}{l}{\textbf{Level 2: gated linear U-Net}} \\
architecture & $5$ levels on the grid of each benchmark, widths $32, 32, 64, 64, 64$; bias-free linear signal path; GELU context encoder \\
grid & fields as channels, padded to $64^2$ (Helmholtz, nonlinear diffusion, Navier--Stokes), $128^2$ (Allen--Cahn) or $256^2$ (Burgers) \\
grid refinement & one level of width $64$ added per refinement (removed per coarsening), so that the coarsest grid stays the same: $4$, $5$, $6$, $7$ levels on $33^2$, $65^2$, $129^2$, $257^2$ (Helmholtz, nonlinear diffusion; \Cref{subsec:mesh}) \\
parameters & about $0.63$M with $5$ levels ($0.42$M, $0.83$M and $1.04$M with $4$, $6$ and $7$ levels) \\
pretraining & $2000$ Adam steps, rate $10^{-3} \to 10^{-5}$, at the initial predictions \\
online training & ring buffer of $1024$ pairs, renewed every $8$ steps; one Adam step per training step on $32$ pairs, rate $10^{-5}$ (Helmholtz, Burgers, Allen--Cahn) or $10^{-4}$ (nonlinear diffusion, Navier--Stokes), chosen on the validation error (\Cref{tab:glr}) \\
synthetic errors & white, $\norm{e} = \sqrt n$, for every PDE \\
field weights in the loss & as in the benchmark's labelled loss: Navier--Stokes velocity $1, 1$, pressure $0.05$; none for single-field PDEs \\
\bottomrule
\end{tabular}
\notes{The same settings for every PDE, except where stated.}
\end{table}

\begin{table}[h]
\centering\footnotesize
\caption{Online Learning Rate of Level~2}
\label{tab:glr}
\setlength{\tabcolsep}{5pt}
\begin{tabular}{l c c c c c}
\toprule
PDE & online rate & validation error (\%) & test error (\%) & test error, pressure (\%) & chosen \\
\midrule
Helmholtz & $10^{-5}$ & 0.431 (0.043) & 0.518 (0.086) & & \checkmark \\
 & $10^{-4}$ & 0.461 (0.005) & 0.552 (0.024) & & \\
\addlinespace
Nonlinear diffusion & $10^{-5}$ & 1.962 (0.776) & 1.406 (0.431) & & \\
 & $10^{-4}$ & 0.878 (0.043) & 0.826 (0.013) & & \checkmark \\
\addlinespace
Burgers 1D & $10^{-5}$ & 0.120 (0.011) & 0.215 (0.029) & & \checkmark \\
 & $10^{-4}$ & 0.126 (0.019) & 0.223 (0.041) & & \\
\addlinespace
Allen--Cahn 1D & $10^{-5}$ & 0.188 (0.022) & 0.162 (0.018) & & \checkmark \\
 & $10^{-4}$ & 0.194 (0.036) & 0.170 (0.032) & & \\
\addlinespace
Navier--Stokes & $10^{-5}$ & 0.220 (0.003) & 0.221 (0.003) & 14.69 (6.44) & \\
 & $10^{-4}$ & 0.211 (0.008) & 0.212 (0.008) & 13.43 (3.34) & \checkmark \\
\bottomrule
\end{tabular}
\notes{Two-level $P$, mean (sample standard deviation) over three seeds of the final models. The validation error alone decides the choice. On Navier--Stokes, the validation and test errors in the third and fourth columns are those of the velocity. The chosen values give the two-level column of \Cref{tab:main}.}
\end{table}

\end{appendices}

\end{document}